\documentclass[11pt,a4paper,twoside,reqno]{amsart}
\pdfoutput=1
\title{AC and ALC solutions of the heterotic $G_2$ system on $\mathbb{R}^4 \times S^3$}
\author{Izar Alonso}
\address[I. Alonso]{ICMAT-CSIC \\C. Nicolás Cabrera, 13-15, 28049 Madrid \\ Spain}
\email{izar.alonso@icmat.es}
\subjclass[2020]{53C07, 53C10, 53C25}
\thanks{The author was supported by the Spanish Ministry of Science and Innovation, through the `Severo Ochoa Programme for Centres of Excellence in R\&D' (Grant CEX2023-001347-S funded by MICIU/AEI/10.13039/501100011033).}

\usepackage[dutch, english]{babel}
\usepackage{fancyhdr,amsmath,amssymb,amsbsy,amsfonts,latexsym,float,color, xcolor,amsthm, hyperref}
\usepackage{graphicx,cite,enumerate,tikz,tikz-cd,cancel,tensor,wasysym,comment,mathtools,enumitem, caption} 
\usetikzlibrary{babel}
\usetikzlibrary{patterns.meta}

\numberwithin{equation}{section} 

\newcommand{\SU}{\mathrm{SU}}
\newcommand{\U}{\mathrm{U}}
\newcommand{\R}{\mathbb{R}}
\newcommand{\C}{\mathbb{C}}
\newcommand{\tr}{\text{tr}}
\newcommand{\iprod}{\mathbin{\raisebox{\depth}{\scalebox{1}[-2]{$\lnot$}}}}
\DeclarePairedDelimiter\abs{\lvert}{\rvert}

\newtheorem{theorem}{Theorem}[section]
\theoremstyle{definition}
\newtheorem{defi}[theorem]{Definition}
\newtheorem{lemma}[theorem]{Lemma}
\newtheorem{ex}[theorem]{Example}

\newtheorem{prop}[theorem]{Proposition}
\newtheorem{cor}[theorem]{Corollary}
\newtheorem{remark}[theorem]{Remark}

\newtheorem*{theoremA}{Theorem A}
\newtheorem*{theoremB}{Theorem B}

\begin{document}

\begin{abstract}
    We construct complete non-Abelian solutions of the heterotic $G_2$ system on the cohomogeneity one manifold $\mathbb{R}^4 \times S^3$. We use as backgrounds the coclosed $G_2$-structures introduced in our previous work, with either $\mathrm{SU}(2)^3$ or $\mathrm{SU}(2)^2 \times \mathrm{U}(1)$ symmetry.
    
    In the first case, we provide a classification of the initial data yielding complete solutions. We find a family of solutions with asymptotically conical (AC) behaviour and asymptotic cone the Bryant--Salamon cone, and a critical solution which is not AC and whose dilaton is unbounded. We also study the concentration of the instantons along the singular orbit as their initial parameters tend to infinity.
    
    In the second case, we start by characterising the space of global $\mathrm{SU}(2)^2 \times \mathrm{U}(1)$-invariant $G_2$-instantons with bounded curvature on the equivariantly trivial $\mathrm{SU}(2)$-bundle. 
    We use these instantons to construct reference solutions whose background metrics are the asymptotically locally conical (ALC) members of the $\mathbb{B}_7$ family. We show that all sufficiently close initial data yield complete ALC solutions, including examples with non-zero flux and non-constant dilaton.
\end{abstract}

\maketitle

\tableofcontents

\section{Introduction}

We study complete solutions of the heterotic $G_2$ system on the spinor bundle of $S^3$, which is diffeomorphic to $\mathbb R^4\times S^3$, and their asymptotic behaviour. We ask which choices of background $G_2$-structures and $G_2$-instantons give rise to complete solutions and how these choices affect the geometry at infinity.

In \cite{Alo22}, we constructed a family of $G_2$-structures $\varphi$ on the spinor bundle of $S^3$, 
subject to the \textit{coclosed} condition, i.e.\ $d *_\varphi \varphi=0 $.
This family is $\SU(2)^2$-invariant and includes an $\SU(2)^3$-invariant subfamily, which can be explicitly expressed in terms of the initial data, consisting of smooth positive functions with certain boundary conditions.
In \cite{Alo23}, we constructed \textit{$G_2$-instantons} -- a distinguished kind of connection, sometimes regarded as a higher dimensional version of anti-self-dual connections on four-manifolds -- on the manifolds equipped with those structures. 
For each $\SU(2)^3$-invariant structure, we obtained an explicit one-parameter family of $G_2$-instantons on the trivial bundle.

One of the motivations for these constructions was the \textit{heterotic $G_2$ system}.
This system involves a $G_2$-structure that can be made coclosed after a conformal transformation, a pair of connections on some vector bundle and the tangent bundle which are respectively $G_2$-instantons, and whose curvatures are coupled by the \textit{heterotic Bianchi identity}.
While there has been extensive interest in this system both from the mathematics and physics communities, few solutions are currently known, especially in the non-compact setting.

The first goal of this paper is to use the $\SU(2)^3$-invariant $G_2$-structures and $G_2$-instantons to construct solutions to the heterotic $G_2$ system. More concretely, we use the heterotic Bianchi identity to find members of this family that give a solution. 
We classify the initial data that give complete solutions.
The generic complete solution has asymptotically conical geometry with the Bryant--Salamon cone as its tangent cone at infinity. We also get a critical solution for one specific choice of initial parameters, which is not AC.

The second goal of this paper is to then reduce the symmetry to $\SU(2)^2\times\mathrm U(1)$ and find $\SU(2)^2\times\mathrm U(1)$-invariant solutions to the heterotic $G_2$ system. 
For that symmetry, \cite{Alo22} supplies the background coclosed $G_2$-structures, but the construction of $G_2$-instantons in \cite{Alo23} was limited to a neighbourhood of the singular orbit. With the goal of using them in the search for heterotic solutions, we now study the space of $\SU(2)^2\times\mathrm U(1)$-invariant $G_2$-instantons on the equivariantly trivial $\SU(2)$-bundle. We give a description of the space of initial parameters giving global instantons with bounded curvature. This extends the works of \cite{Lotay17, ST24} on the ALC members of the $\mathbb{B}_7$ family.

We then use these instantons to construct solutions to the heterotic $G_2$ system with $\SU(2)^2\times\mathrm U(1)$ symmetry. We do so by taking a reference solution, whose background metric is one of the (torsion-free) ALC members of the $\mathbb{B}_7$ family, and showing that all sufficiently nearby smooth initial data give a complete solution.

This paper and the preceding works \cite{Alo22, Alo23} provides not only examples and existence results but also a method for constructing complete solutions of the heterotic \(G_2\) system from families of invariant coclosed \(G_2\)-structures and \(G_2\)-instantons.
It would be interesting to investigate to what extent this approach can be extended to other non-compact cohomogeneity one manifolds admitting torsion-free \(G_2\)-metrics.
In the AC setting, natural candidates are the other two Bryant–Salamon manifolds -- the bundles of anti-self-dual 2-forms over \(S^4\) and \(\mathbb{CP}^2\) -- or the AC limit of the \(\mathbb C_7\) family. In the ALC setting, one could consider the \(\mathbb D_7\) family of \(G_2\)-metrics \cite{FHN21}.

\subsection*{Layout and main results} 

In Section \ref{sec:prelim}, we describe the necessary background on $G_2$ geometry, and the heterotic $G_2$ system, including a summary of the known solutions to it to the best of the author's knowledge. We also give a brief description of cohomogeneity one manifolds and two types of asymptotic behaviour for non-compact manifolds with one end: asymptotically conical and asymptotically locally conical.

In Section \ref{sec:Alo22summary}, we review the construction of $\SU(2)^3$-invariant coclosed $G_2$-structures and $G_2$-instantons on the spinor bundle of $S^3$ from \cite{Alo22, Alo23}. We present the setup and some key points of the proof.

In Section \ref{sec:ACsols}, we construct exact examples of solutions to the heterotic $G_2$ system, by first solving the heterotic Bianchi identity locally, and then classifying their maximal extensions. We also study the asymptotic behaviour of the global solutions found, and find that a generic complete solution is asymptotically conical and its AC limit is the torsion-free Bryant--Salamon cone over the standard nearly K\"ahler manifold $S^3\times S^3$. We also get a critical solution which is complete but not AC.
The main result of this section is the following theorem.

\begin{theoremA}
Let $M=\mathbb R^4\times S^3$ with its standard
$\SU(2)^3$-action, and fix $\alpha'>0$.
There is a family of invariant solutions of the heterotic
$G_2$ system, parametrized by
$
 b_0>0, \Phi_0\in\mathbb R,
 x_1,\widehat x_1\geq0.
$
Here $b_0$ is a scale parameter for the singular orbit, $\Phi_0$ is the value of the dilaton there, and $x_1,\widehat x_1$ are the parameters of the gauge and tangent instanton connections. Their maximal extensions satisfy the following classification.
\begin{enumerate}
 \item[(i)] If
 $
  \alpha'e^{-\Phi_0}(x_1-\widehat x_1)<1,
 $
 the local solution extends to a smooth complete solution on  $M$. Its dilaton is bounded and converges to a finite limit.  The $G_2$-structure is asymptotically conical to the  torsion-free Bryant--Salamon cone over the standard nearly  K\"ahler manifold $S^3\times S^3$, with rate $-3$ when both instanton  parameters are positive or both vanish, and rate $-2$ when  exactly one vanishes.
 \item[(ii)] If
 $
  x_1=\frac{e^{\Phi_0}}{\alpha'},
 \widehat x_1=0,
 $
 the local solution also extends to a smooth complete solution  on $M$. This solution is not asymptotically conical and its  dilaton is unbounded below. 
 \item[(iii)] If
 $
  \alpha'e^{-\Phi_0}(x_1-\widehat x_1)>1,
 $
 or if
 $
  \alpha'e^{-\Phi_0}(x_1-\widehat x_1)=1 $ and $ \widehat x_1>0,
 $
 the maximal solution is incomplete.
\end{enumerate}
\end{theoremA}

For fixed $x_1>0$ and $\widehat x_1=0$, varying $\Phi_0$ gives the same trichotomy as in the family of solutions of the IIB system on $T^*S^3$ constructed by Foscolo and Garc\'ia-Fern\'andez \cite[Theorem~5.1]{FGF26}. The critical value, in our case $\Phi_0=\log(\alpha'x_1)$, separates the complete AC solutions from the incomplete ones. Both critical solutions are complete with dilaton tending to $-\infty$, and in particular Foscolo and García-Fernández recover the complete solution of Chamseddine–Volkov/Maldacena–Nunez \cite{CV97, MN01}.
In both cases the $S^3$-fibres of the principal orbits have asymptotically constant radius.

In Section \ref{sec:U1-background}, we describe $\SU(2)^2 \times \U(1)$-invariant coclosed $G_2$-structures, which appear as a special case in \cite{Alo22}. We also study $G_2$-instantons on such manifolds with $\SU(2)^2 \times \U(1)$-symmetry; their study was started in \cite{Alo23}, but was only completed locally. 
We will restrict our study to manifolds which are asymptotically locally conical (ALC), since that is the case for all but the limit case of the family of $G_2$-metrics known as the $\mathbb{B}_7$ family. This family will later be used as a starting point to construct ALC solutions of the heterotic $G_2$ system.
Denoting by $\mathcal D_\varphi$ the space of initial instanton parameters $(f_1,g_1)$ in $\R^2$ such that the corresponding instanton extends globally and has bounded curvature, 
we show that there is some constant $p_*>0$ and a continuous strictly
increasing function $b_\varphi$ such that
\begin{equation}
 \mathcal D_\varphi=(\{0\}\times\mathbb R)\ \cup\
 \left\{(f_1,g_1):g_1>p_*,\
              0<|f_1|\leq b_\varphi(g_1)\right\}.
\end{equation}
The vertical axis corresponds to Abelian instantons, while the rest corresponds to irreducible instantons.
This section extends the related work of \cite{Lotay17, ST24} from the torsion-free background to the coclosed one.

In Section \ref{sec:ALCsols}, we construct solutions to the heterotic $G_2$ system near the ALC members of the $\mathbb{B}_7$ family. The main result is the following theorem.

\begin{theoremB}
Fix $\alpha'>0$ and $b_0>0$. Let $\varphi=\varphi(A_1, A_2, b_0)$ be
any torsion-free ALC member of the $\mathbb B_7$ family, and let $a_{1,3}$ be the cubic coefficient of $A_1$.
For every $\Phi_0 \in \R$, $(f_1,g_1)\in\operatorname{int}\mathcal D_{\varphi}$,
there is an open neighbourhood of $(\Phi_0, a_{1,3}, f_1,g_1, f_1,g_1)$ in
$\mathbb R^6$ such that each initial point
in this neighbourhood gives a smooth complete invariant solution of the heterotic $G_2$ system with both induced metrics ALC and bounded dilaton.

For every $(\Phi_0, a_{1,3},f_1,g_1,\widehat f_1,\widehat g_1)$ in this neighbourhood satisfying
$
(g_1)^2+2(f_1)^2 \ne(\widehat g_1)^2+2(\widehat f_1)^2,
$
the flux is non-zero and the dilaton is non-constant.
\end{theoremB}

\subsection*{Acknowledgements}
The author would like to thank Mateo Galdeano, Mario García-Fernández and Jason Lotay for helpful discussions.
Part of this research was conducted while visiting the Okinawa Institute of Science and Technology (OIST) through the Theoretical Sciences Visiting Program (TSVP) Thematic Program New Frontiers in Gauge Theory, Topology and Physics.

\subsection*{AI declaration}
ChatGPT Astra was used during the preparation of this document, mainly for computations and proofreading. It also did some assistance with the mathematical ideas, writing, and literature searching.
All mathematical arguments were either by the author or independently checked by them.

\section{Preliminaries}\label{sec:prelim}

We start by describing some background necessary for this paper. In \ref{sec:G2inssummary} we define $G_2$-structures and their different types, and $G_2$-instantons.
In \ref{sec:heteroticG2} we introduce the heterotic $G_2$ system and give a summary of its known solutions to the best of the author's knowledge.
In \ref{sec:coh1} we recall the definition of cohomogeneity one manifolds and their characterization by their group diagram.
In \ref{subsec:ACALC} we recall the definition of the two asymptotic behaviours of relevance for this paper: AC and ALC.

\subsection{\texorpdfstring{$G_2$}{G2}-geometry}\label{sec:G2inssummary}

A \textit{$G_2$-structure} on a smooth seven-manifold $M$ is a smooth 3-form $\varphi$ on $M$ such that, at every $p \in M$, there exists a linear isomorphism $T_p M \cong \R^7$ with respect to which $\varphi_p \in \Lambda^3(T_p^* M)$ corresponds to the standard associative form $-e^{123}-e^{145}+e^{167}-e^{246}-e^{257}-e^{347}+e^{356} \in \Lambda^3(\R^7)^*$. 
Equivalently, a $G_2$-structure is a $G_2$-subbundle of the general frame bundle of $M$.

We refer to a manifold equipped with a $G_2$-structure as an \textit{almost $G_2$-manifold}.
A $G_2$-structure $\varphi$ induces a Riemannian metric $g_\varphi$ and volume form $\text{vol}_\varphi$ on $M$ such that
$$
(X \iprod \varphi ) \wedge (Y \iprod \varphi ) \wedge \varphi = 6g_\varphi (X,Y) \text{vol}_\varphi.
$$
We define the \textit{coassociative form} as the 4-form $\psi= * \varphi$, where $*:=*_\varphi$ is the Hodge star operator induced by $(g_\varphi, \text{vol}_\varphi)$.

We can write a decomposition $\Omega^2 = \Omega_7^2 \oplus \Omega_{14}^2$ into irreducible $G_2$ representations of pointwise dimensions 7 and 14, where
\begin{equation*}
\begin{array}{rl}
    \Omega_7^2&= \{ \beta \in \Omega^2 \ | \ {*} (\varphi \wedge \beta)=2 \beta \}, \\
    \Omega_{14}^2& = \{ \beta \in  \Omega^2 \ | \ {*} (\varphi \wedge \beta)= -\beta \}= \{ \beta \in \Omega^2 \ | \ \beta \wedge \psi=0 \}.
\end{array}
\end{equation*}
We can similarly write a decomposition of $\Omega^3= \Omega_1^3 \oplus \Omega_7^3 \oplus \Omega_{27}^3$ into irreducible $G_2$ representations of pointwise dimension 1, 7 and 27:
\begin{equation*}
\begin{array}{rl}
    \Omega_1^3&= \{ f \varphi \ | \ f \in \Omega^0 \}, \\
    \Omega_7^3&= \{ X \iprod \psi \ | \ X \in \Gamma(TM) \}, \\
    \Omega_{27}^3&= \{ \gamma \in \Omega^3 \ | \ \gamma \wedge \varphi=0, \gamma \wedge \psi=0 \}.
\end{array}
\end{equation*}

\begin{prop}\cite[Proposition 1]{Bryant05}
\label{prop:torsionforms}
For any $G_2$-structure $\varphi \in  \Omega^3_+(M)$, there exist unique differential forms $\tau_0 \in \Omega^0(M)$, $\tau_1 \in \Omega^1$, $\tau_2 \in \Omega^2_{14}$ and $\tau_3 \in \Omega^3_{27}$ so that the following equations hold:
\begin{equation}\label{eq:dvarphi}
    d \varphi = \tau_0 \psi + 3 \tau_1 \wedge \varphi + {*} \tau_3,
\end{equation}
\begin{equation}\label{eq:dpsi}
    d \psi = 4 \tau_1 \wedge \psi + \tau_2 \wedge \varphi.
\end{equation}
\end{prop}
The quadruple of forms $(\tau_0, \tau_1, \tau_2, \tau_3)$ defined by (\ref{eq:dvarphi}) and (\ref{eq:dpsi}) will be referred to as the \textit{intrinsic torsion forms} of $\varphi$.
We can classify $G_2$-structures into different types, depending on which components of the torsion vanish:
\begin{enumerate}[label=(\roman*)]
    \item torsion-free ($\nabla \varphi=0$): $\tau_0 =\tau_1 =\tau_2 = \tau_3 =0$; 
    \item closed ($d \varphi=0$): $\tau_0 =\tau_1 = \tau_3 =0$; 
    \item coclosed ($d \psi=0$): $\tau_1 =\tau_2 =0$; 
\end{enumerate}
We say $(M, \varphi)$ is a \textit{$G_2$-manifold} if $\varphi$ is a torsion-free $G_2$-structure on $M$, and we will call the induced metric $g_\varphi$ a \textit{$G_2$-metric}.
For $G_2$-manifolds, the metric is Ricci-flat and the holonomy group is contained in the exceptional Lie group $G_2$.

We say that $\varphi$ is \textit{conformally coclosed} if it is conformal to a coclosed $G_2$-structure, i.e.\ there exists $u \in C^\infty (M)$ such that $\varphi_0 =e^{-3u} \varphi$ is coclosed.
The induced metric, volume form and Hodge star transform as
\[
g_{\varphi_0}=e^{-2u}g_{\varphi},
\quad
\operatorname{vol}_{\varphi_0}=e^{-7u}\operatorname{vol}_{\varphi},
\quad
*_{\varphi_0} \alpha=e^{(-7+2k)u}*_{\varphi}\alpha,
\]
where $\alpha\in\Omega^k(M)$.
In particular, the coassociative form transforms as
$
\psi_0=e^{-4u}\psi.
$
Thus, if $\varphi_0$ is coclosed, then $d (e^{-4u} \psi)=0$ and the torsion forms corresponding to $\varphi$ satisfy
\begin{equation}\label{confcoclosedtorsion}
\tau_1 = d u, \qquad \tau_2=0.
\end{equation}

\begin{defi}[$G_2$-instanton]
A connection $A$ on a principal bundle $P \rightarrow M$ is a \textit{$G_2$-instanton} if 
$$
F_A \wedge \psi=0.
$$
Equivalently, it is a $G_2$-instanton if and only if $\pi_7(F_A)=0$, where $\pi_7: \Omega^2 \rightarrow \Omega^2_7$ is the orthogonal projection, or if and only if
$$
F_A \wedge \varphi = - * F_A.
$$
\end{defi}

\begin{remark}
While some authors only define $G_2$-instantons over manifolds with a torsion-free $G_2$-structure, we can state this definition in a more general setup.
A sufficient condition for the instanton equation to not be overdetermined is $\varphi$ being conformally coclosed.
\end{remark}

\subsection{The heterotic \texorpdfstring{$G_2$}{G2} system}\label{sec:heteroticG2}

The heterotic $G_2$ system, as it appears in \cite{Lotay21}, is the following system, whose equations come from \cite[Section 2]{Ossa17}. 

\begin{defi}
The \textit{heterotic $G_2$ system} on a seven-manifold $M$ with $G_2$-structure $\varphi$ and coassociative form $\psi$ is comprised of the following degrees of freedom.
\begin{itemize}
    \item Geometric fields: \textit{scalar field} $\lambda \in \R$; \textit{dilaton} $\Phi \in C^\infty(M)$; and \textit{flux} $H \in \Omega^3(M)$.
    \item Gauge fields:
        a \textit{gauge connection} $A \in \mathcal{A}(E)$, where $E \rightarrow M$ is a vector bundle and  $A$ is a $G_2$-instanton; 
        and a \textit{tangent bundle connection} $\Theta \in \mathcal{A}(TM)$ such that $\Theta$ is a $G_2$-instanton. 
\end{itemize}
Let $\alpha' \neq 0$ be a (small) real constant, related to the string scale, and known as the \textit{string parameter}.
The heterotic $G_2$ system consists of the following relations between the geometric fields and the intrinsic torsion forms:
\begin{align}
    \tau_0 &=\dfrac{3}{7} \lambda; \\
    \tau_1 &=\dfrac{1}{2} d \Phi; \\
    \tau_2 &=0; \\
    H &= \dfrac{1}{6} \tau_0 \varphi - \tau_1 \iprod \psi - \tau_3;
    \label{eq:H}
\end{align}
together with the \textit{anomaly cancellation condition} or \textit{heterotic Bianchi identity} that relates the curvatures of the gauge fields:
\begin{equation}\label{eq:bianchi-identity}
    dH = \frac{\alpha'}{4} (\tr F_A \wedge F_A - \tr R_\Theta \wedge R_\Theta).
\end{equation}
\end{defi}

The first equation imposes constant $\tau_0$ and gives us the scalar field. The second and third equations correspond to the conformally coclosed condition \eqref{confcoclosedtorsion}.
Note that the Bianchi identity can hold only if 
\begin{equation}
    p_1(E)=p_1(M) \in H_{dR}^4(M).
\end{equation}

There has been substantial interest in the heterotic $G_2$ system, both from mathematicians and from physicists.
The heterotic $G_2$ system was first studied in the physics literature in \cite{GN95, Gauntlett01, FI02, FI03, Gauntlett04a, Gauntlett04b, Ivanov05, Lukas11, GLL12}.
It appeared in the mathematics literature for the first time in \cite{FIUVdim78}, where Fern\'andez et al.\ constructed the first explicit compact solutions, with non-zero field strength, non-flat instanton and constant dilaton, based on nilmanifolds. 
Clarke et al.\ \cite{CGFT20} studied the moduli space of solutions on compact manifolds and proved that the space of infinitesimal deformations, modulo automorphisms, is finite dimensional. 
They also provided a new family of solutions to this system, on $T^3$ bundles over K3 surfaces. 
Another compact example of a solution to a more general formulation of the system arises from the $\SU(2)^3\times\U(1)$-invariant homogeneous coclosed $G_2$-structure on $S^3\times S^3\times S^1$ constructed by
Fino, Mart\'in-Merch\'an and Raffero in \cite{FMR24},  with flat instantons, constant $\tau_0\ne0$ and non-zero flux satisfying $dH=0$.
On the same manifold and on certain compact nilmanifolds, del Barco, Fowdar and Moreno \cite{dBFM26} construct isometric solutions with a non-flat Abelian instanton and $dH\ne0$.
Clarke et. al.\ \cite{CGMT26} prove a large-volume existence theorem
for the heterotic $G_2$ system on compact manifolds
with vanishing first Betti number, by deforming a torsion-free $G_2$-structure.
In the non-compact setting, 
Harland and Nölle \cite{HN11} constructed solutions by conformally deforming cones over nearly Kähler six-manifolds. 
Hinoue and Yasui \cite{HY14} constructed $\SU(2)^2\times\U(1)$-invariant solutions on $\mathbb R^4\times S^3$ with an Abelian gauge connection and without the tangent curvature term in the Bianchi identity.

Since the physical theory leading to the heterotic $G_2$ system is obtained at first order via a perturbative expansion of heterotic string theory in the string parameter $\alpha'$, there has also been interest in finding solutions to a relaxed version of the system, where the tangent instanton condition is satisfied only to first order in $\alpha'$. Solutions to the relaxed system have been found in \cite{FIUVas15} on the quaternionic Heisenberg group, in
\cite{Lotay21} over contact Calabi--Yau seven-manifolds, and in \cite{GS24} over 3-$(\alpha, \delta)$-Sasaki manifolds and $(\alpha, \delta)$-Sasaki manifolds.

This system can be regarded as the seven-dimensional analogue of the \textit{Hull--Strominger system} \cite{[30]Strominger, Hull}
and as part of the larger class of \textit{heterotic systems}. 

\subsection{Cohomogeneity one manifolds}\label{sec:coh1}

We are interested in searching for solutions to the heterotic $G_2$ system on manifolds with a cohomogeneity one action.
A \textit{cohomogeneity one} manifold is a connected smooth Riemannian manifold with an action by isometries of a compact connected Lie group $G$ having an orbit of codimension one.
We consider the canonical projection $M\to M/G$ onto the orbit space $M/G$, which is a one-dimensional topological manifold, possibly with boundary, and equip it with the quotient topology relative to the projection.
Assuming that $M$ is simply connected, the inverse images of the interior points of the orbit space $M/G$ are known as \emph{principal orbits}, while the inverse images of the boundary points are called \emph{singular orbits}. 

For a non-compact cohomogeneity one manifold with one singular orbit, $M/G$ is homeomorphic to $[0,\infty)$. 
It can be shown that there are exactly two isotropy types, represented by the \textit{principal isotropy group} $K$ and the \textit{singular isotropy group} $H$. We choose these representatives so that $K\subset H$.
Each principal $G$-orbit is then equivariantly diffeomorphic to $G/K$, and $M_{\mathrm{sing}} \cong G/H$. The collection $G \geq H \geq K$, together with the subgroup
inclusions, is called the \textit{group diagram}. The homogeneous
space $H/K$ is a sphere, and the group diagram determines $M$
up to $G$-equivariant diffeomorphism.
We refer the reader for example to \cite{AB15}
for a full description of cohomogeneity one manifolds.

Cohomogeneity one techniques have been proven to be very useful for the construction of non-compact examples in special holonomy, but have scarcely been used in the context of the heterotic $G_2$ system, with examples being the aforementioned settings of \cite{HN11, HY14}.
In the broader context of heterotic systems, \cite{AS22} does a classification of balanced non-K\"ahler $\SU(3)$-structures motivated by the search for solutions to the Hull--Strominger system, but obstructions were found.
Foscolo and García-Fernández very recently used cohomogeneity one for the study of heterotic systems in \cite{FGF26}, to find solutions of the IIB system.

\subsection{Asymptotically conical and asymptotically locally conical geometry}\label{subsec:ACALC}

Non-compact manifolds with one end, such as cohomogeneity one manifolds with one singular orbit, may exhibit different types of behaviour at their asymptotic end.
One of them is asymptotically conical behaviour, which we now describe.
Let $M$ be a smooth Riemannian manifold of dimension $7$ and let $(\Sigma, g_\Sigma)$ be a closed $6$-dimensional smooth Riemannian manifold. The Euclidean cone over $\Sigma$ is the manifold $C(\Sigma) = (0, \infty) \times \Sigma$ endowed with the (incomplete) Riemannian metric $g_C = dr^2 + r^2 g_\Sigma$. We call $\Sigma$ the \textit{link} of the cone.

\begin{defi}
A $G_2$-structure $\varphi$ on a manifold $M$ is an \textit{asymptotically conical (AC) $G_2$-structure} with rate $\nu < 0$ and asymptotic cone $(C(\Sigma), \varphi_C)$, if there exists a compact set $K \subset M$, a positive number \( R\) and a diffeomorphism 
$
\Psi: \left( R,\infty \right) \times \Sigma \xrightarrow{\sim} M \setminus K
$,
such that for any $k \geq 0$ we have, for \( r \rightarrow \infty\),
\begin{equation*}
	\abs*{\nabla^k_{g_C}\left( \Psi^* \varphi - \varphi_C \right)}_{g_C} = O\left( r^{\nu - k} \right).
\end{equation*}
Here, \( g_C\) is the cone metric on \( C(\Sigma)\) induced by $\varphi_C$ and given by \( g_C = dr^2 + r^2 g_{\Sigma}\) and $\nabla_{g_C}$ is the Levi–Civita connection of $g_C$.
A pair $(M, \varphi)$ is called an \textit{asymptotically conical $G_2$-manifold}, if $\varphi$ is a torsion-free asymptotically conical $G_2$-structure on $M$.
\end{defi}

A manifold with an asymptotically conical $G_2$-structure is automatically an asymptotically conical Riemannian manifold with the same rate.

We may also encounter manifolds which are asymptotic at infinity to a circle bundle over a cone, with the fibres having constant finite length. Such manifolds are called asymptotically locally conical (ALC). We now recall the definition of an asymptotically locally conical $G_2$-structure.

\begin{defi}\label{def:ALC-G2}
A $G_2$-structure $\varphi$ on a manifold $M$ is called
\emph{asymptotically locally conical} (ALC) with rate $\nu<0$
if there exist a compact set $K\subset M$, a principal circle
bundle $\pi:Y\to\Sigma$ over a closed Riemannian five-manifold
$(\Sigma,g_\Sigma)$, a connection $1$-form $\eta$ on this bundle,
constants $R,\ell>0$ and a diffeomorphism
$
 \Psi:(R,\infty)\times Y \xrightarrow{\sim} M \setminus K
$
such that, for some circle-invariant $G_2$-structure
$\varphi_{\mathrm{ALC}}$ on $(R,\infty)\times Y$ inducing the metric
\[
 g_{\mathrm{ALC}}=dr^2+r^2\pi^*g_\Sigma+4\ell^2\eta\otimes\eta,
\]
we have, for every $k\geq0$,
\[
 \left|\nabla_{g_{\mathrm{ALC}}}^{\,k}
 \bigl(\Psi^*\varphi-\varphi_{\mathrm{ALC}}\bigr)
 \right|_{g_{\mathrm{ALC}}}
 =O(r^{\nu-k})\qquad\text{as }r\to\infty.
\]
With this convention, the circumference of the asymptotic circle is \(4\pi\ell\).
\end{defi}

ALC geometries generalise the asymptotically locally flat (ALF) hyperk\"ahler metrics.

\section{\texorpdfstring{$\SU(2)^3$}{SU(2)3}-invariant \texorpdfstring{$G_2$}{G2}-structures and \texorpdfstring{$G_2$}{G2}-instantons}
\label{sec:Alo22summary}

Consider the manifold $\R^4 \times S^3$, which is a cohomogeneity one manifold with group diagram $\SU(2)^2 \supset \Delta \SU(2) \supset \{ 1 \}$. The principal orbits are isomorphic to $S^3 \times S^3$, and the singular orbit is isomorphic to $S^3$.
We consider the embedding $\R^4 \times S^3 \hookrightarrow \mathbb{H} \times \mathbb{H}$ and let $\SU(2) \times \SU(2)$ act via
$$
(a_1 , a_2) \cdot (p,q) = (a_1 p, a_1 q \bar{a}_2).
$$
$\R^4 \times S^3$ is diffeomorphic to the total space of the spinor bundle $\mathcal{S} \rightarrow S^3$ over the 3-sphere, which can be described as the quotient 
$$
\dfrac{\SU(2) \times \SU(2) \times \R^4}{\Delta \SU(2)},
$$
where $\SU(2)$ is acting on the right diagonally. This manifold was first studied by Bryant and Salamon in \cite{BS89}, where the authors used it to construct the first examples of complete $G_2$-manifolds, which were explicit and had $\SU(2)^3$-symmetry.

We are interested in a particular family of coclosed $G_2$-structures on the spinor bundle of $S^3$ constructed in \cite{Alo22}, presenting $\SU(2)^3$ invariance, and a family of explicit $\SU(2)^3$-invariant $G_2$-instantons constructed on the corresponding manifolds in \cite{Alo23}. This family of instantons extends to the coclosed setting the work of \cite{Lotay17}. 
In this section we review the construction of \cite{Alo22, Alo23}.

\begin{theorem}\label{thm:4.9}
\cite[Theorem 4.9]{Alo22}
On the cohomogeneity one manifold $M=\R^4 \times S^3$
there is a family of $\SU(2)^2$-invariant coclosed $G_2$-structures which is given by three smooth functions $A_1, A_2, A_3:[0,\infty) \rightarrow \R$, positive for $t>0$,
satisfying the boundary conditions at $t=0$ around the singular orbit
\begin{equation}\label{bdry}
A_i(t)= \dfrac{t}{2} + O(t^3), \quad A_i \text{ odd,}
\end{equation}
and a non-zero parameter $b_0$.
Moreover, any $\SU(2)^2$-invariant coclosed $G_2$-structure constructed from a half-flat $\SU(3)$-structure is in this family.
\end{theorem}

The parameter $b_0$ is related to the size of the singular orbit, and we assume it to be positive.

\begin{theorem}\label{thm:4.5}
\cite[Theorem 4.5]{Alo23}
Let $M=\R^4 \times S^3$, with an $\SU(2)^3$-invariant coclosed $G_2$-structure given by $A_1$ and $b_0 >0$ as in \cite[Theorem 4.9]{Alo22}. 
There is an explicit 1-parameter family of $\SU(2)^3$-invariant $G_2$-instantons with gauge group $\SU(2)$ on the bundle $P_1$, given by
\begin{equation}\label{eq:Ax1}
\theta^{x_1}= \dfrac{x_1 A_1 e^{\int_{1/2}^t F(\xi) d\xi}}{1 + x_1 \int_0^t e^{\int_{1/2}^\eta F(\xi) d\xi} d\eta} \sum_{i=1}^3 T_i \otimes \eta_i^+,
\end{equation}
where
$$
F(t)=-\dfrac{\dot{A}_1}{A_1} + \dfrac{1}{A_1}- \dfrac{A_1}{B_1^2},
$$
and $x_1 \in [0, \infty)$.
Given such $x_1$ we denote the resulting instanton by $\theta^{x_1}$, and $\theta^0$ is the trivial flat connection.
\end{theorem}

We recall some key points of the construction.
First, we observe that any cohomogeneity one $G_2$-structure on the principal part can be regarded as a 1-parameter family of invariant $\SU(3)$-structures $(\omega(t), \Omega_1(t) +i \Omega_2(t))$ on the principal orbit:
\begin{equation}\label{eq:G2 structure}
\begin{array}{ll}
\varphi = \text{d}t \wedge \omega(t) + \Omega_1(t),
\quad \psi= \dfrac{\omega^2(t)}{2} - \text{d}t \wedge \Omega_2 (t).
\end{array}
\end{equation}

We consider
$\SU(2)^2$-invariant \textit{half-flat} $\SU(3)$-structures (that is, $d \omega^2=0, d \Omega_1=0$) which can be described by
six real-valued functions $A_i, B_i$ of $t \in \R^+$, $i=1,2,3$  \cite{MS13, Schulte10}. 
Concretely,
\begin{equation}
\begin{array}{ll}\label{eq:SU(3)structure}
\omega &= 4 \sum_{i=1}^3 A_i B_i \eta_i^- \wedge \eta_i^+, \\
\Omega_1 &= 8 B_1 B_2 B_3 \eta_{123}^- -4 \sum_{i,j,k=1}^3 \epsilon_{ijk} A_i A_j B_k  \eta_i^+ \wedge \eta_j^+ \wedge \eta_k^-, \\
\Omega_2 &= -8 A_1 A_2 A_3 \eta_{123}^+ +4 \sum_{i,j,k=1}^3 \epsilon_{ijk} B_i B_j A_k  \eta_i^- \wedge \eta_j^- \wedge \eta_k^+,
\end{array}
\end{equation}
where $\eta_{123}^\pm= \eta_1^\pm \wedge \eta_2^\pm \wedge \eta_3^\pm$.
The compatible metric determined by this $\SU(3)$-structure on $(0, \infty) \times G/K$ is:
\begin{equation}\label{eq:g}
g = dt^2 +
\sum_{i=1}^3 (2A_i)^2 \eta_i^+ \otimes \eta_i^+ + \sum_{i=1}^3 (2B_i)^2 \eta_i^- \otimes \eta_i^-.
\end{equation}
The variable $t$ is arclength for this metric.
The forms $\eta_i^{\pm}$ are constructed as follows:
first, we write 
$
\mathfrak{su}(2) \oplus \mathfrak{su}(2) = \mathfrak{su}^+(2) \oplus \mathfrak{su}^-(2),
$
and let $\{ T_i \}_{i=1}^3$ be a basis for $\mathfrak{su}(2)$ such that $[T_i, T_j] = 2 \epsilon_{ijk} T_k$. Then
$$
T_i^+=(T_i, T_i), \quad T_i^-=(T_i, -T_i),
$$
define a basis for $\mathfrak{su}^+(2)$ and $\mathfrak{su}^-(2)$ respectively.
The forms $\{ \eta_i^+ \}_{i=1}^3$ and $\{ \eta_i^- \}_{i=1}^3$ denote the dual basis to $\{ T_i^+ \}_{i=1}^3$ and $\{ T_i^- \}_{i=1}^3$ respectively, 
and their structure equations are
$$
\begin{array}{ll}
\text{d} \eta_i^+ = -\epsilon_{ijk} (\eta_j^+ \wedge \eta_k^+ + \eta_j^- \wedge \eta_k^-), \\
\text{d} \eta_i^- = -2\epsilon_{ijk} \eta_j^- \wedge \eta_k^+.
\end{array}
$$

For the rest of this review, we assume that there is an extra $\SU(2)$ symmetry in the family of Theorem \ref{thm:4.9}, 
as in the setup of Theorem \ref{thm:4.5}.
The extra $\SU(2)$-symmetry means $A_1 =A_2 =A_3$ and $B_1 =B_2 =B_3$. The additional symmetry is the right-diagonal action on the principal  orbits. Equivalently, the full $\SU(2)^3$ action is
$
(a_1, a_2, a_3) \cdot (p, q) = (a_1 p \bar{a}_3, a_1 q \bar{a}_2),
$
and the group diagram is
\[
 \SU(2)^3
 \ \supset\ \Delta_{1,2}\SU(2)\times\SU(2)
 \ \supset\ \Delta_{1,2,3}\SU(2).
\]

The coclosed condition $d\psi =0$ is then equivalent to the following equation
\begin{equation}\label{coclosed}
    (A_1 B_1)^\cdot= \dfrac{A_1^2 + B_1^2}{2B_1},
\end{equation}
where overdots denote differentiation with respect to $t$.
By Theorem \ref{thm:4.9}, 
for a given $A_1$ satisfying the boundary condition \eqref{bdry} and $b_0$, there is a unique $B_1$ solving the equation above. The function $B_1$ has the following boundary behaviour:
\begin{equation}\label{bdryB1}
    B_1(t) = b_0 + O (t^2), \qquad B_1 \text{ even}.
\end{equation}
There is a complicated but explicit expression of $B_1$ in terms of $A_1$ and $b_0$. We refer the interested reader to \cite[Section 3.4.1]{Alo22} for it.
The torsion form $\tau_0$ vanishes for every member of the $\SU(2)^3$-invariant family.

The instantons $\theta =\theta^{x_1}$ in \eqref{eq:Ax1} have gauge group $\SU(2)$ and appear on the equivariantly trivial bundle which we denote $P_1$. This is one of the two $\SU(2)^2$-invariant $\SU(2)$-bundles, the other one being topologically trivial but not equivariantly trivial. We call this other choice of bundle the identity bundle, and denote it by $P_\mathrm{id}$.
For a detailed discussion of the description and classification of principal bundles in cohomogeneity one manifolds, we refer the reader to \cite[Sections 4.1-4.2]{AMW25}.
The $\SU(2)^3$-invariant instantons on $P_1$ can generally be written as
\begin{equation}\label{eq:3.2b}
\theta 
=x \left( \sum_{i=1}^3 T_i \otimes \eta_i^+ \right) 
\end{equation}
and the instanton condition reduces to the following ODE:
\begin{equation}\label{instantonODE}
 \dot x
 =\frac{x}{A_1}
   \left(1-\frac{A_1^2}{B_1^2}-x\right).
\end{equation}
Note that here we used a slightly different notation than in \cite{Alo23} for the function $x$ for simplicity, which was denoted by $x^+$ in the reference.
In this notation, the boundary condition for $x$ is:
\begin{equation}
x(t) = \dfrac{x_1}{2} t^2+ O(t^4).
\end{equation}
The curvature of these instantons is
\begin{equation}\label{Fthetax1}
 F_\theta
 =\sum_{\mathrm{cyc}}T_i\otimes
 \left[
   \dot x\,\mathrm dt\wedge\eta_i^+
   +2x(x-1)\eta_j^+\wedge\eta_k^+
   -2x\eta_j^-\wedge\eta_k^-
 \right].
\end{equation}
We also note that $x \equiv 0$ if and only if $x_1=0$.

\begin{remark}
    When we ask for $d \varphi =0$ too (therefore leading to a holonomy $G_2$ manifold), the $G_2$-structure $\varphi$ reduces to the Bryant--Salamon torsion-free $G_2$-structure \cite{BS89}. 
    This corresponds to the following initial data in our family: 
    $$A_1(r)=\dfrac{r}{3} \sqrt{1-r^{-3}}, 
    \quad B_1(r) =\dfrac{r}{\sqrt{3}},
    \quad b_0 =\dfrac{1}{\sqrt{3}},
    $$
    where $r \in [1, + \infty)$ is a coordinate defined implicitly by
$
t(r)= \int_1^r (1-s^{-3})^{-1/2} ds.
$
    In this case, the instantons $\theta^{x_1}$ recover Clarke's family of $G_2$-instantons \cite{Clarke14}.    
These were the first examples of $G_2$-instantons on $\R^4 \times S^3$ with the Bryant--Salamon $G_2$-holonomy metric.

The Bryant--Salamon $G_2$-structure is AC, as we now describe.
Let $\varphi_C$ be the $G_2$-structure on $(0,\infty)\times S^3\times S^3$,
similarly determined by $A_1=\frac r3,$ $B_1=\frac r{\sqrt3}.$ It is a torsion-free conical $G_2$-structure, with metric
\[ g_C=\mathrm dr^2+\frac{4r^2}{9}\sum_{i=1}^3\eta_i^+\otimes\eta_i^+
      +\frac{4r^2}{3}\sum_{i=1}^3\eta_i^-\otimes\eta_i^-.\]
It is the cone over the homogeneous nearly K\"ahler manifold $S^3\times S^3$, and it is the asymptotic cone of the Bryant--Salamon metric. We call $\varphi_C$ the \emph{Bryant--Salamon cone}.
\end{remark}

\section{AC solutions of the heterotic \texorpdfstring{$G_2$}{G2} system}\label{sec:ACsols}

Our goal is to find a solution to the heterotic $G_2$ system on the spinor bundle of $S^3$ with a $G_2$-structure $\widetilde\varphi$ that is conformal to one of the $\SU(2)^3$-invariant coclosed $G_2$-structures $\varphi = \varphi(A_1, b_0)$ of \cite{Alo22}. 
We express the conformal rescaling in terms of the dilaton $\Phi$ by
\[
 \widetilde\varphi=e^{\frac32\Phi}\varphi,
 \qquad
 \widetilde g=e^\Phi g,
 \qquad
 \widetilde\psi=e^{2\Phi}\psi.
\]
The gauge fields or instanton connections used for our search will be the ones from Theorem \ref{thm:4.5}. 
Since $\Theta$ is a connection on $TM$, we explain in Section \ref{subsec:tangent-instanton} how a principal bundle instanton for $\varphi$ gives a metric connection on $TM$ satisfying the instanton equation for $\widetilde\varphi$.
In Section \ref{subsec:local} we write the system of ODEs that the solutions have to solve, and use the theory of singular initial value problems to find local solutions near the singular orbit. These local solutions are uniquely determined by the initial data $(\alpha', b_0, \Phi_0, x_1, \widehat x_1)$, and therefore, if they extend, they fix a member $A_1$ of the family in Theorem \ref{thm:4.9}.
In Section \ref{subsec:global} we derive precise conditions on the initial parameters for the local solutions to extend to global complete solutions. 
In Section \ref{subsec:asymptotics} we study the asymptotic behaviour of the solutions. In particular, if $\alpha' e^{- \Phi_0}(x_1 - \widehat x_1)<1$, the $G_2$-structure $\widetilde \varphi$ is asymptotically conical to the torsion-free Bryant--Salamon cone, with rate either $-3$ or $-2$.
Finally, in Section \ref{subsec:heterotic-concentration} we study
the behaviour of the solutions as $x_1,\widehat x_1\to\infty$.
We give conditions under which they converge away from the singular
orbit to a solution with constant dilaton and Bryant--Salamon
$G_2$-structure. We also show that both curvature terms in the
Bianchi identity concentrate along the singular orbit with the
same weight, so their singular contributions cancel.

\subsection{Tangent bundle instantons}
\label{subsec:tangent-instanton}

Let $\widehat\theta$ be a smooth connection on the trivial
principal $\SU(2)$-bundle $P_1\to M$, where
$M=\mathbb R^4\times S^3$. We will later choose $\widehat\theta$
from the family in \cite[Theorem~4.5]{Alo23}, whose expression
on the principal orbit is
\[
 \widehat\theta
 =\widehat x\sum_{i=1}^3T_i\otimes\eta_i^+.
\]
We explain how to use $\widehat\theta$ to construct a smooth
metric connection $\Theta$ on $(TM,\widetilde g)$ (see for example \cite[Section 19]{Mic08}).
Choose an orthogonal representation
$\rho:\SU(2)\to\mathrm{SO}(7)$ and consider the
associated vector bundle
\[
 E_\rho=P_1\times_\rho\mathbb R^7.
\]
The Euclidean inner product on $\mathbb R^7$ defines a fibre
metric $\langle\cdot,\cdot\rangle_\rho$ on $E_\rho$, and
$\widehat\theta$ induces a compatible connection $\nabla^\rho$.
Its curvature is
\[
 F_{\nabla^\rho}=\rho_*(F_{\widehat\theta}).
\]

To obtain a connection on $TM$, we identify these two bundles isometrically. Since $P_1$ is trivial, we identify $E_\rho$, which is also trivial, with $M\times(\mathbb H\oplus\operatorname{Im}\mathbb H)$. Using the left-invariant frame on $S^3\cong\SU(2)$, we identify its fibre at $(p,q)$ with $T_{(p,q)}M$ by
$(u,v)\mapsto(u,qv)$.
In this frame the differential of the action of $(a_1,a_2,a_3)$ is given by
$
(u,v)\mapsto(a_1u\bar a_3,\operatorname{Ad}_{a_2}v).
$
We give $E_\rho$ this fibre action.
Taking the isometric factor in the fibrewise polar decomposition of this bundle identification gives a smooth orientation-preserving bundle isometry
\[
 \mathcal E:
 (E_\rho,\langle\cdot,\cdot\rangle_\rho)
 \longrightarrow(TM,\widetilde g).
\]
Since both fibre metrics are invariant, uniqueness of the polar decomposition implies that $\mathcal E$ is equivariant.

We transport $\nabla^\rho$ through $\mathcal E$ by setting
$
 \nabla^\Theta_XY
 =\mathcal E\left(
    \nabla^\rho_X(\mathcal E^{-1}Y)
   \right),
$
where $X,Y\in\Gamma(TM)$.
This connection preserves $\widetilde g$, and its curvature is
\begin{equation}\label{eq:induced-tangent-curvature}
 R_\Theta
 =\mathcal E\circ\rho_*(F_{\widehat\theta})
             \circ\mathcal E^{-1}.
\end{equation}
The construction is smooth on all of $M$, so $\Theta$ is
smooth across the singular orbit.

Then, if $\widehat{\theta}$ is a $G_2$-instanton, we have
\[
 R_\Theta\wedge\widetilde\psi
 =e^{2\Phi}\,
   \mathcal E\circ
   \rho_*(F_{\widehat\theta}\wedge\psi)
   \circ\mathcal E^{-1}
 =0,
\]
so $\Theta$ is a $G_2$-instanton for $\widetilde\varphi$.

For our construction, identify $\SU(2)$ with the unit quaternions and use the representation
\begin{equation}\label{eq:quaternionic-tangent-representation}
 \rho(a)(u,v)=(ua^{-1},v).
\end{equation}
It is orthogonal, and its differential is
\[
 \rho_*(T)(u,v)=(-uT,0),
 \qquad T\in\mathfrak{su}(2)\cong\operatorname{Im}\mathbb H.
\]
For the invariant connections considered here, the group action pulls back the gauge potential $\widehat\theta$ to $\operatorname{Ad}_{a_3}\widehat\theta$. Thus the above fibre action preserves the connection
$
\nabla^\rho(u,v)=(\mathrm du-u\widehat\theta,\mathrm dv),
$
and hence $\Theta$ is invariant.

In the local orthonormal frame obtained by applying
$\mathcal E$ to an associated-bundle frame, the connection
matrix of $\Theta$ is therefore
\[
 \widehat x\sum_{i=1}^3\rho_*(T_i)\otimes\eta_i^+.
\]
The trivial $\mathbb R^3$ summand gives a parallel rank-three
subbundle of $TM$, so $\Theta$ is reducible as an
$\mathrm{SO}(7)$-connection. On the other hand, $\rho_*$ is
injective, so \eqref{eq:induced-tangent-curvature} shows that
$\Theta$ is non-flat if and only if $\widehat\theta$ is non-flat.

We now fix the trace convention used in the Bianchi identity.
For the standard 
basis $T_1,T_2,T_3$, 
the representation
\eqref{eq:quaternionic-tangent-representation} satisfies
\[
 \operatorname{tr}_{\mathbb R^7}
 \bigl(\rho_*(T_i)\rho_*(T_j)\bigr)
 =-4\delta_{ij}.
\]
Consequently, if
$F_{\widehat\theta}=\sum_{i=1}^3T_i\otimes\widehat F_i$, then
\begin{equation}\label{eq:tangent-Pontryagin-trace}
 \operatorname{tr}_{\mathbb R^7}(R_\Theta\wedge R_\Theta)
 =-4\sum_{i=1}^3\widehat F_i\wedge\widehat F_i.
\end{equation}
On the gauge side, we use the real trace of the defining complex two-dimensional representation, regarded as a real four-dimensional
representation. This gives
\[
 \operatorname{tr}_{\mathbb R^4}(T_iT_j)=-4\delta_{ij},
\]
so the gauge and tangent curvature terms have the same trace normalization.

\begin{remark}[Trace normalization]
Other normalizations of the invariant bilinear forms may be
used, provided their coefficients are included consistently
in the Bianchi identity. 
For example, using the ordinary complex trace on the gauge
side gives
$
 \operatorname{tr}_{\mathbb C^2}(T_iT_j)=-2\delta_{ij}.
$
\end{remark}

\subsection{Local solutions}
\label{subsec:local}

Consider the $G_2$-instantons
\[
 \theta=x\sum_{i=1}^3T_i\otimes\eta_i^+,
 \qquad
 \widehat\theta=\widehat x
                 \sum_{i=1}^3T_i\otimes\eta_i^+,
\]
i.e.\ $x, \widehat{x}$ are solutions of \eqref{instantonODE},
and let $\Theta$ be the metric connection on $TM$ induced by
$\widehat\theta$ through the representation $\rho$, as in the previous section. From now on, we will fix $\alpha'>0$, since changing the sign of $\alpha'$ is equivalent to switching $\theta$ and $\widehat \theta$.
Since $\tau_0=0$, solutions will have scalar field $\lambda=0$.
Therefore, the flux can be written as
\begin{equation}\label{H}
    H=-\widetilde *
 \bigl(\mathrm d\widetilde\varphi
       -2\,\mathrm d\Phi\wedge\widetilde\varphi\bigr).
\end{equation}

\begin{prop}
\label{prop:bianchi-dilaton}In the setup above, the heterotic Bianchi identity gives the following system of singular ODEs:
\begin{align}
 \dot A_1
 &=\frac12\left(1-\frac{A_1^2}{B_1^2}\right)
 -\frac{\alpha'e^{-\Phi}}{16A_1^2}
 \left[
   x^2
      \left(3-2x +\frac{A_1^2}{B_1^2}\right)
   -\widehat x^2
      \left(3-2\widehat x+\frac{A_1^2}{B_1^2}\right)
 \right],
 \label{eq:Abianchi-dilaton-odes}
 \\
 \dot B_1 &=\frac{A_1}{B_1} +\frac{\alpha'e^{-\Phi}B_1}{16A_1^3} \left[x^2 \left(3-2x+\frac{A_1^2}{B_1^2}\right) -\widehat x^2       \left(3-2\widehat x+\frac{A_1^2}{B_1^2}\right)  \right],
\label{eq:Bbianchi-dilaton-odes}
 \\
 \dot\Phi
 &=-\frac{\alpha'e^{-\Phi}}{8A_1^3}
 \left[
   x^2
      \left(3-2x-3\frac{A_1^2}{B_1^2}\right)
   -\widehat x^2
      \left(3-2\widehat x-3\frac{A_1^2}{B_1^2}\right)
 \right].
 \label{eq:Phibianchi-dilaton-odes}
\end{align}
\end{prop}

\begin{proof}
We use the abbreviations
\[
 \eta_{ijk}
 :=\sum_{\mathrm{cyc}}
       \eta_i^+\wedge\eta_j^-\wedge\eta_k^-,
 \qquad
 \eta_{jk}
 :=\sum_{\mathrm{cyc}}
       \eta_j^+\wedge\eta_k^+
       \wedge\eta_j^-\wedge\eta_k^-.
\]
Both sums run over the cyclic permutations of $(1,2,3)$; the
symbols on the left denote the full sums.
The structure 
equations imply
\begin{equation}\label{eq:bianchi-orbit-identities}
 \mathrm d\eta_{123}^+
 =-2\eta_{jk},
 \qquad
 \mathrm d\eta_{ijk}
 =2\eta_{jk}.
\end{equation}

On four-forms, the conformal transformation of the Hodge star is $\widetilde *=e^{-\Phi/2}*$.
Consequently,
it follows from \eqref{H} that 
\[
 H=e^\Phi
 \left[
   -*\mathrm d\varphi
   +\frac12\dot\Phi\,*(\mathrm dt\wedge\varphi)
 \right].
\]
We compute
\[
\begin{aligned}
-*\mathrm d\varphi&=\frac{24A_1^3}{B_1^2}(B_1\dot B_1-A_1)\eta_{123}^+ +8A_1(B_1\dot B_1-A_1)\eta_{ijk}, \\
*(\mathrm dt\wedge\varphi)=\Omega_2 &=-8A_1^3\eta_{123}^+   +8A_1B_1^2\eta_{ijk},
\end{aligned}
\]
and get
\begin{equation}\label{eq:bianchi-geometric-H}
\begin{aligned}
 H={}
 4e^\Phi A_1^3
 \left[
   \frac{6(B_1\dot B_1-A_1)}{B_1^2}-\dot\Phi
 \right]\eta_{123}^+
 +4e^\Phi A_1
 \left[
   2(B_1\dot B_1-A_1)+B_1^2\dot\Phi
 \right]\eta_{ijk}.
\end{aligned}
\end{equation}

Using the formula from \eqref{Fthetax1} for $F_\theta$ and taking the trace of its wedge square yields
\[
\begin{aligned}
 \frac{\alpha'}4
 \operatorname{tr}(F_\theta\wedge F_\theta)
 &=-12\alpha'x(x-1)\dot x\,
       \mathrm dt\wedge\eta_{123}^+
   +4\alpha'x\dot x\,
       \mathrm dt\wedge\eta_{ijk}
   +8\alpha' x^2(x-1)\eta_{jk}\\
 &=-\alpha'\,\mathrm d
 \left[
   \bigl(4x^3-6x^2\bigr)\eta_{123}^+
   -2x^2\eta_{ijk}
 \right].
\end{aligned}
\]
Similarly, the induced tangent connection  satisfies
\[
 \frac{\alpha'}4
 \operatorname{tr}(R_\Theta\wedge R_\Theta)
 =-\alpha'\,\mathrm d
 \left[
   \bigl(4\widehat x^3
          -6\widehat x^2\bigr)\eta_{123}^+
   -2\widehat x^2\eta_{ijk}
 \right].
\]

It follows that the Bianchi identity determines $H$ up to a closed
three-form in the span of $\eta_{123}^+$ and $\eta_{ijk}$.
By \eqref{eq:bianchi-orbit-identities} such a closed three-form must be a constant multiple of
$\eta_{123}^++\eta_{ijk}$.
Hence 
\begin{equation}\label{eq:bianchi-integrated-H}
 H= 2\alpha'
 \left[
   x^2(3-2x)
   -\widehat x^2(3-2\widehat x)
 \right]\eta_{123}^+
 +
 2\alpha'
 \left[
   x^2-\widehat x^2
 \right]\eta_{ijk}
 +C\bigl(\eta_{123}^++\eta_{ijk}\bigr)
\end{equation}
for some constant $C$.

Taking the limit at $t=0$ in \eqref{eq:bianchi-geometric-H} and \eqref{eq:bianchi-integrated-H} and comparing them gives $C=0$.
Finally, we equate the coefficients of $\eta_{123}^+$ and $\eta_{ijk}$ in \eqref{eq:bianchi-geometric-H} and \eqref{eq:bianchi-integrated-H}. Rearranging and using \eqref{coclosed} gives the expressions \eqref{eq:Abianchi-dilaton-odes}--\eqref{eq:Phibianchi-dilaton-odes}.
\end{proof}

The flux of a solution to the previous system \eqref{eq:Abianchi-dilaton-odes}--\eqref{eq:Phibianchi-dilaton-odes} is
\begin{equation}\label{eq:complete-solution-H}
 H=2\alpha'\left[
 x^2(3-2x)-
 \widehat x^2(3-2\widehat x)
 \right]\eta_{123}^+
 +2\alpha'\left(x^2-\widehat x^2\right)\eta_{ijk}.
\end{equation}

\begin{remark}\label{rmk:x1x10}
We note that $H \equiv 0$ if and only if $x=\widehat x$, which similarly holds if and only if $x_1 =\widehat x_1$. This is also equivalent to the dilaton being constant. In this case, the equations \eqref{eq:Abianchi-dilaton-odes}--\eqref{eq:Bbianchi-dilaton-odes} become the torsion-free ODEs, and therefore the background metric becomes the Bryant--Salamon $G_2$-metric.
This cancellation is analogous to that occurring in the so-called \emph{standard embedding} in heterotic string theory, where the gauge connection is induced instead by the Levi-Civita connection.

The same background is recovered in the limit $\alpha' \rightarrow 0$
with fixed initial data, irrespective of the choice of $x_1$ and $\widehat x_1$. Physically, this corresponds to the limit in which the geometric equations decouple from the gauge fields.
\end{remark}

We now solve the system of ODEs from the previous proposition 
together with the two instanton equations
\begin{align}
\label{eq:xexistence-instanton-odes}
 \dot x&=\frac{x}{A_1}
       \left(1-\frac{A_1^2}{B_1^2}-x\right),
 \\
 \label{eq:xhatexistence-instanton-odes}
 \dot{\widehat x}&=\frac{\widehat x}{A_1}
       \left(1-\frac{A_1^2}{B_1^2}-\widehat x\right).
\end{align}

To find smooth local solutions, we will use the following result from Malgrange \cite{Mal74} (see also \cite[Theorem 4.7]{FH17} for the statement below).

\begin{theorem}
\label{thm:4.7}
Consider the singular initial value problem
\begin{equation}\label{eq:4.8}
\dot{y} = \dfrac{1}{t} M_{-1}(y) + M (t, y),
\quad
y(0) = y_0,
\end{equation}
where $y$ takes values in $\R^k$, $M_{-1}: \R^k \rightarrow \R^k$ is a smooth function of $y$ in a neighbourhood of $y_0$ and $M : \R \times \R^k \rightarrow \R^k$ is smooth in $t, y$ in a neighbourhood of $(0, y_0)$. Assume that
\begin{enumerate}[label=(\roman*)]
    \item $M_{-1} (y_0) = 0$;
    \item $h \text{Id} - d_{y_0} M_{-1}$ is invertible for all $h \in \mathbb{N}$, $h \geq 1$.
\end{enumerate}
Then there exists a unique solution $y(t)$ of (\ref{eq:4.8}). Furthermore $y$ depends continuously on $y_0$ satisfying (i) and (ii).
\end{theorem}

We can now prove the following proposition.

\begin{prop}[Smooth solutions near the singular orbit]
\label{prop:heterotic-local-existence}
Fix $\alpha'>0$, $b_0>0$, $\Phi_0\in\mathbb R$, and
$x_1,\widehat x_1\geq0$.
There is a unique smooth local solution of
\eqref{eq:Abianchi-dilaton-odes},
\eqref{eq:Bbianchi-dilaton-odes},
\eqref{eq:Phibianchi-dilaton-odes},
\eqref{eq:xexistence-instanton-odes} and
\eqref{eq:xhatexistence-instanton-odes}
with
$A_1$ odd, $B_1,\Phi,x,\widehat x$ even, and boundary conditions:
\begin{equation}\label{eq:heterotic-initial-data}
\begin{gathered}
 A_1(t)=\frac t2+O(t^3),\qquad
 B_1(0)=b_0,\qquad \Phi(0)=\Phi_0,\\
 x(t)=\frac{x_1}{2}t^2+O(t^4),\qquad
 \widehat x(t)=\frac{\widehat x_1}{2}t^2+O(t^4).
\end{gathered}
\end{equation}
Around the singular orbit, they have the following expansions:
\begin{align}
 A_1(t)
 &=\frac t2-
 \left[
  \frac1{24b_0^2}
  +\frac{\alpha'e^{-\Phi_0}}{16}
      (x_1^2-\widehat x_1^2)
 \right]t^3+O(t^5),
 \label{eq:Aheterotic-local-expansions}
 \\
 B_1(t)
 &=b_0+
 \left[
  \frac1{4b_0}
  +\frac{3\alpha'e^{-\Phi_0}b_0}{16}
      (x_1^2-\widehat x_1^2)
 \right]t^2+O(t^4),
 \label{eq:Bheterotic-local-expansions}
 \\
 \Phi(t)
 &=\Phi_0-
 \frac{3\alpha'e^{-\Phi_0}}{8}
      (x_1^2-\widehat x_1^2)t^2+O(t^4),
\label{eq:Phiheterotic-local-expansions}
\\
 x(t)&=\frac{x_1}{2}t^2-\left[\frac{x_1}{12b_0^2}+\frac{x_1^2}{4}
   -\frac{\alpha'e^{-\Phi_0}}{16}\,x_1(x_1^2-\widehat x_1^2)\right]t^4+O(t^6),
 \label{eq:xheterotic-local-expansions}\\
 \widehat x(t)&=\frac{\widehat x_1}{2}t^2-\left[\frac{\widehat x_1}{12b_0^2}+\frac{\widehat x_1^2}{4}
   -\frac{\alpha'e^{-\Phi_0}}{16}\,\widehat x_1(x_1^2-\widehat x_1^2)\right]t^4+O(t^6).
 \label{eq:xhatheterotic-local-expansions}
\end{align}
\end{prop}

\begin{proof}
The equations are singular at $t=0$, so we need to use the theory of singular initial value problems. While we know explicitly the expressions of $B_1$, $x$ and $\widehat x$, due to their complexity, we find it easier to solve a system of 5 singular ODEs for $(A_1, B_1, \Phi, x, \widehat x)$. We start by setting $\xi=t^2$
and 
$y=(y_1, \dots, y_5)$, with
\[
 A_1=t\,y_1(\xi),\qquad B_1=y_2(\xi),\qquad
 \Phi=y_3(\xi),\qquad
 x=\xi y_4(\xi),\qquad
 \widehat x=\xi y_5(\xi).
\]
The transformed system has the form
\[
\frac{\mathrm dy}{\mathrm d\xi}
 =\dfrac{1}{\xi}M_{-1}(y)+ N(\xi,y),
\]
where $N$ is smooth near the initial point
\[
 y_0=\left(\frac12,b_0,\Phi_0,
                   \frac{x_1}{2},\frac{\widehat x_1}{2}\right)
\]
and
\begin{equation}\label{M-1}
 M_{-1}(y)=\left(
 \frac14-\frac{y_1}{2},\ 0,\ 0,\
 y_4 \left(\frac1{2y_1}-1\right),\
 y_5 \left(\frac1{2y_1}-1\right)
 \right).
\end{equation}
The expression for \eqref{M-1} follows from \eqref{eq:Abianchi-dilaton-odes}--\eqref{eq:Phibianchi-dilaton-odes} and \eqref{eq:xexistence-instanton-odes}, \eqref{eq:xhatexistence-instanton-odes}.
We have $M_{-1}(y_0)=0$, 
and 
\[
 \mathrm d_{y_0}M_{-1}=
 \begin{pmatrix}
 -\tfrac12&0&0&0&0\\
 0&0&0&0&0\\
 0&0&0&0&0\\
 -x_1&0&0&0&0\\
 -\widehat x_1&0&0&0&0
 \end{pmatrix}.
\]
Its eigenvalues are $-1/2,0,0,0,0$. In particular,
$h\operatorname{Id}-\mathrm d_{y_0}M_{-1}$ is invertible for every
positive integer $h$.
Malgrange's singular initial value theorem therefore gives a unique smooth solution in a neighbourhood of the singular orbit.
Returning to $t$ yields the required parities. 
Finally, substitution of the initial expansions into the equations
determines the coefficients in
\eqref{eq:Aheterotic-local-expansions}--\eqref{eq:xhatheterotic-local-expansions}.
\end{proof}

\begin{remark} We recall that we have explicit expressions for $B_1$, $x$ and $\widehat{x}$ in terms of $A_1$. Similarly, we can also write an explicit expression for the dilaton in terms of $A_1$:
\begin{equation}\label{eq:dilaton-integral}
\begin{aligned}
e^{\Phi(t)}
&=e^{\Phi_0}-\frac{\alpha'}{8}
\int_0^t \frac{x(s)^2}{A_1(s)^3}
\left(3-2x(s)-3\frac{A_1(s)^2}{B_1(s)^2}\right)\,\mathrm ds\\
&\quad+\frac{\alpha'}{8}
\int_0^t \frac{\widehat x(s)^2}{A_1(s)^3}
\left(3-2\widehat x(s)-3\frac{A_1(s)^2}{B_1(s)^2}\right)\,\mathrm ds.
\end{aligned}
\end{equation}
To obtain it we multiply \eqref{eq:Phibianchi-dilaton-odes} by $e^\Phi$ and integrate.
\end{remark}

To solve the system in Proposition \ref{prop:bianchi-dilaton}, we can alternatively do a change of variable from $t$ to a radial variable adapted to the instanton formulas. This suitably chosen change of variable allows us to reduce our previous systems of equations to a single ordinary differential equation for $z=A_1 \dot{u}$. Once this equation has been solved, the remaining variables can be recovered provided some positivity conditions are satisfied. The main advantage from this point of view is that those conditions will determine which local solutions yield complete solutions to the heterotic $G_2$ system.

The two instantons share the same integrating factor.
We use its primitive as a new radial variable, normalized at
the singular orbit.
Any smooth solution with the initial data
\eqref{eq:heterotic-initial-data} determines a function $u$ by
\[
 u(0)=0,\qquad
 \dot u(t)
 =t\exp\left(\int_0^t
       \left[F(s)-\frac1s\right]\mathrm ds\right),
\]
where $F$ is the function appearing in \eqref{eq:Ax1}.
The integrand extends smoothly through zero, so $\dot u>0$
for $t>0$ and
\[
 u(t)=\frac{t^2}{2}+O(t^4).
\]
With the parameters normalized by
\eqref{eq:heterotic-initial-data}, the instanton formulas become
\begin{equation}\label{eq:heterotic-instantons-u}
 x=\frac{x_1A_1\dot u}{1+x_1u},
 \qquad
 \widehat x
 =\frac{\widehat x_1A_1\dot u}{1+\widehat x_1u}.
\end{equation}
We now define
\[
 z(u) \coloneqq A_1\dot u,\qquad S(u) \coloneqq e^\Phi B_1^2.
\]
We want to write the ODEs for these functions with the new variable $u$.
Since $\ddot u=F\dot u$, 
we have 
\[
 z'=1-\frac{A_1^2}{B_1^2}.
\]
The primes denote differentiation with respect to $u$.
The previous formulas together with equations \eqref{eq:Abianchi-dilaton-odes}--\eqref{eq:Phibianchi-dilaton-odes} give
\[
 S'=\frac{2e^\Phi A_1^2+\frac{\alpha'}2(x^2-\widehat x^2)}z,
 \qquad
 S''=-\frac{\alpha'}{z^2}(x^2-\widehat x^2).
\]
Since $S(0)=e^{\Phi_0}b_0^2$ 
and, taking limits, we have $S'(0)=e^{\Phi_0}$, 
integration yields 
\begin{equation}\label{eq:heterotic-explicit-S}
 S(u)=e^{\Phi_0}b_0^2
 +\bigl[e^{\Phi_0}-\alpha'(x_1-\widehat x_1)\bigr]u
 +\alpha'\log\frac{1+x_1u}{1+\widehat x_1u}.
\end{equation}
We can quickly check that
\begin{equation}\label{eq:heterotic-scalar-reduction}
 z'=1-\frac{zS'}{2S}-\frac{z^2S''}{4S},
 \qquad z(0)=0,
\end{equation}
and equation \eqref{eq:heterotic-explicit-S} determines $S$ explicitly
in terms of $u$ and the initial parameters. Therefore, we can solve the  initial value problem \eqref{eq:heterotic-scalar-reduction} and determine
$z$ without having to solve simultaneously for the other functions.

Once $z$ is known, the remaining functions are recovered from
\begin{equation}\label{eq:heterotic-reconstruction}
 \begin{aligned}
 \Phi'
 &=\frac12\frac{\mathrm d}{\mathrm du}\log(2S'+zS'')
   -\frac{zS''}{4S},\\
 e^\Phi A_1^2
 &=\frac{zS'}2+\frac{z^2S''}4,\\
 \frac{\mathrm dt}{\mathrm du}
 &=\frac{e^{-\Phi/2}}z
   \sqrt{\frac{zS'}2+\frac{z^2S''}4},
 \end{aligned}
\end{equation}
with $\Phi(0)=\Phi_0$ and $t(0)=0$. Finally,
$B_1^2=e^{-\Phi}S$, and the instanton functions are given by
\eqref{eq:heterotic-instantons-u}.
Direct differentiation verifies the original equations.

\subsection{Complete global solutions}\label{subsec:global}
We now determine the initial parameters for which the local
solutions extend to complete solutions.

\begin{theorem}\label{thm:main}
Fix $\alpha'>0$, $b_0>0$, $\Phi_0\in\mathbb R$ and
$x_1,\widehat x_1\geq0$ satisfying
\begin{equation}\label{eq:heterotic-complete-region}
 \alpha'e^{-\Phi_0}(x_1-\widehat x_1)<1.
\end{equation}
The local solution of
Proposition~\ref{prop:heterotic-local-existence} extends to every
$t\geq0$ and defines a smooth complete solution of the heterotic
$G_2$ system on $\mathbb R^4\times S^3$. 
Its dilaton is bounded, and the instanton functions satisfy
\begin{equation}
 0\leq x(t),\widehat x(t)<1.
\end{equation}
\end{theorem}

\begin{proof}
We first prove positivity of the function $z$ and continuation in the variable $u$.
We note that this part of the argument also applies when equality holds in
\eqref{eq:heterotic-complete-region}, which will be useful in the next proposition. Differentiating
\eqref{eq:heterotic-explicit-S} gives 
\[
\begin{aligned}
S'(u)
&=e^{\Phi_0}-\alpha'(x_1-\widehat x_1)
  +\frac{\alpha'(x_1-\widehat x_1)}
         {(1+x_1u)(1+\widehat x_1u)},\\
S''(u)
&=\frac{\alpha'(\widehat x_1-x_1)
\bigl(x_1+\widehat x_1+2x_1\widehat x_1u\bigr)}
{(1+x_1u)^2(1+\widehat x_1u)^2}.
\end{aligned}
\]
We will see that $S>0$ and whenever $0<z(u) \leq u$,
\begin{equation}\label{eq:zS}
\frac{zS'}2+\frac{z^2S''}4>0.
\end{equation}
If $x_1\leq\widehat x_1$, then $S''\geq0$, so $S'(u) \geq S'(0) >0$ and also $S>0$. 
If $x_1>\widehat x_1$, then $S'>0$ and $S>0$, while $S''<0$, but 
\[
 S'+\frac u2S''
 =e^{\Phi_0}-\alpha'(x_1-\widehat x_1)
 +\frac{\alpha'}{2u}
  \left[\frac1{(1+\widehat x_1u)^2}
              -\frac1{(1+x_1u)^2}\right]>0.
\]
In either case, whenever $0<z(u) \leq u$,
\eqref{eq:zS} holds.

The local solution of \eqref{eq:heterotic-scalar-reduction} enters the region $\{ (u,z)\in \R^2 \, | \, 0<z<u \}$. 
It cannot leave it through $\{z=0\}$, where the
scalar equation gives $z'=1$, or through $\{z=u\}$, where $z'<1$. Hence
\begin{equation}\label{eq:heterotic-positive-region}
 0<z(u)<u.
\end{equation}
On bounded $u$-intervals, the equation \eqref{eq:heterotic-scalar-reduction} is regular,
$z$ is bounded and $2S'+zS''$ stays bounded away from zero.
The vector field at $z=0$ also prevents $z$ from tending to zero
at a finite positive endpoint. 
Thus $z$ extends to every $u\geq0$. For $u>0$, the quantities
$S$, $z$ and $2S'+zS''$ remain positive, so
\eqref{eq:heterotic-reconstruction} gives smooth functions
$\Phi,A_1,B_1,x,\widehat x$ and $t$, with
$\mathrm dt/\mathrm du>0$. These determine a smooth solution
of the original system on the interval covered by $t$.

To prove that this interval is unbounded, we now use the
strict inequality \eqref{eq:heterotic-complete-region}.
Since $0<z<u$, it follows that 
\[
 \lim_{u \rightarrow \infty} 2S'+zS''=
 2\bigl[e^{\Phi_0}-\alpha'(x_1-\widehat x_1)\bigr]>0,
 \qquad
 \frac{zS''}{S}=O(u^{-2}).
\]
Integrating the equation for $\Phi$ in \eqref{eq:heterotic-reconstruction} therefore shows that $\Phi$ is bounded. Moreover, for sufficiently large $u$,
\begin{equation}\label{eq:dtdu}
 \frac{\mathrm dt}{\mathrm du}
 =\frac{e^{-\Phi/2}\sqrt{2S'+zS''}}{2\sqrt z}
 \geq \frac{C}{\sqrt u},
\end{equation}
for some constant $C>0$. 
Integrating this inequality gives
$t(u)\to\infty$ as $u\to\infty$.
Since $t$ is a radial arclength coordinate for
$g$, and its sublevel sets are compact, $g$ is complete.
The boundedness of $\Phi$ implies that $\widetilde g=e^\Phi g$
is complete as well.

Finally, the formulas
\[
 x(u)=\frac{x_1z(u)}{1+x_1u},
 \qquad
 \widehat x(u)=
 \frac{\widehat x_1z(u)}{1+\widehat x_1u},
\]
together with $0<z<u$, give
$0\leq x,\widehat x<1$ for $u>0$.
The same inequalities hold at the singular orbit, where
$x(0)=\widehat x(0)=0$.
\end{proof}

\begin{remark}
The inequality $\alpha' e^{-\Phi_0} (x_1 - \widehat x_1) <1$ induces a bound for the cubic parameter $a_{1,3}$ in $A_1(t)=t/2 +a_{1,3}t^3+O(t^5)$:
$$
a_{1,3}\geq -\dfrac{1}{24b_0^2} -\dfrac{x_1 + \widehat x_1}{16}, 
$$
with equality if and only if $x_1=\widehat x_1=0$.
\end{remark}

The next proposition shows that
\eqref{eq:heterotic-complete-region} is the exact region of
complete solutions with bounded dilaton. It also identifies one
additional complete solution, for fixed $\alpha'$, $b_0$ and
$\Phi_0$, on the boundary of this region.

\begin{prop}\label{prop:heterotic-boundary}
Suppose $x_1,\widehat x_1\geq0$ and
\[
 \alpha'e^{-\Phi_0}(x_1-\widehat x_1)\geq1.
\]
The maximal solution is complete if and only if
\begin{equation}\label{eq:heterotic-complete-boundary}
 \widehat x_1=0,
 \qquad x_1=\frac{e^{\Phi_0}}{\alpha'}.
\end{equation}
In particular, this solution is not AC and its dilaton is
unbounded below.
\end{prop}

\begin{proof}
In the variable $u$, radial arclength for $\widetilde g$ is given by 
\begin{equation}\label{eq:heterotic-radial-length}
 \frac{\mathrm d\rho}{\mathrm du}
 =\frac1z\sqrt{\frac{zS'}2+\frac{z^2S''}4}.
\end{equation}
Because the principal orbits are compact, completeness is
equivalent to divergence of this radial length at the maximal end.

Suppose first that $\alpha'e^{-\Phi_0}(x_1-\widehat x_1)=1$.
The positivity argument in the proof of Theorem~\ref{thm:main}
applies for every finite $u$:
since $0<z<u$, $S''<0$ (as $x_1 > \widehat x_1$) and $2S'+zS''>0$,
equation \eqref{eq:heterotic-scalar-reduction} gives
\[
 0<1-z'
 =\frac{z}{4S}(2S'+zS'')
 \leq\frac{zS'}{2S}
 \leq\frac{uS'}{2S}.
\]
If $\widehat x_1>0$, $S$ converges to a positive limit 
and $S'=O(u^{-2})$, 
so the right-hand side in the equation above is $O(u^{-1})$. Hence
$z'=1-O(u^{-1})$, and integration yields
$z=u+O(\log u)$.
Thus $d\rho /du=O(u^{-3/2})$ 
and the radial length is finite, so the metric is incomplete.
On the other hand, if we have $\widehat x_1=0$, then 
\[
 S\sim\alpha'\log u,\qquad
 S'\sim\frac{\alpha'}u,\qquad
 S''\sim-\frac{\alpha'}{u^2}.
\]
The preceding inequality gives $z'\to1$ and hence $z/u\to1$. 
Equation \eqref{eq:heterotic-radial-length} and the dilaton
equation therefore yield
\[
 \frac{\mathrm d\rho}{\mathrm du}
 \sim\frac{\sqrt{\alpha'}}{2u},
 \qquad
 \Phi'\sim-\frac1{2u}.
\]
Thus the radial length diverges and $\Phi\to-\infty$. 
On each principal orbit, the metric coefficients \(z(2S'+zS'')\) and \(4S\) each occur with multiplicity three. Taking the square root of the determinant, the orbit volume is therefore proportional to
\[
\bigl[z(2S'+zS'')\bigr]^{3/2}(4S)^{3/2}.
\]
Since \(z(2S'+zS'')\to\alpha'>0\) and \(S\sim 2\sqrt{\alpha'}\,\rho\), the orbit volume grows like \(\rho^{3/2}\).
Integrating in radial arclength gives volume growth of order \(R^{5/2}\), whereas a seven-dimensional AC metric has volume growth of order \(R^7\).

Finally, suppose $\alpha'e^{-\Phi_0}(x_1-\widehat x_1)>1$. Then $x_1>\widehat x_1$, $S''<0$, and $S'$ decreases from $S'(0)=e^{\Phi_0}>0$ to $e^{\Phi_0}-\alpha'(x_1-\widehat x_1)<0$. It therefore vanishes at a finite value of $u$, and hence $2S' +zS''$ must also vanish at a smaller value of $u$, say $u_*$. 
Up to its first zero, $0<z<u$; at that zero $S$ and $z$ remain positive and finite. 
Consequently, when $u$ tends to $u_*$, $d\rho /du \rightarrow 0$ and so it has a finite integral. Thus the metric is incomplete.
\end{proof}

\subsection{Asymptotic behaviour of the solutions}
\label{subsec:asymptotics}

We now determine the asymptotic behaviour of the complete solutions
of Theorem~\ref{thm:main}. Let $\Sigma=S^3\times S^3$ and set
\[
 g_\Sigma
 =\frac49\sum_{i=1}^3\eta_i^+\otimes\eta_i^+
  +\frac43\sum_{i=1}^3\eta_i^-\otimes\eta_i^-.
\]
We write $g_C=\mathrm dr^2+r^2g_\Sigma$ and
let $\varphi_C$ be the torsion-free $G_2$-structure on the
Bryant--Salamon cone with metric $g_C$.

\begin{prop}\label{prop:heterotic-AC}
Every solution of Theorem~\ref{thm:main} satisfies
\begin{equation}\label{eq:AC-first-limits}
 A_1(t)\sim\frac t3,\qquad
 B_1(t)\sim\frac t{\sqrt3},\qquad
 \Phi(t)\longrightarrow\Phi_\infty\in\mathbb R
 \qquad\text{as }t\to\infty,
\end{equation}
and any instanton with non-zero initial parameter has limit $2/3$.
The structure $\widetilde\varphi$ is asymptotically conical
with asymptotic cone $\varphi_C$. More precisely:
\begin{enumerate}
 \item[(i)] If $x_1=\widehat x_1$, then $x=\widehat x$, $\Phi=\Phi_0$, $H=0$.
 The structure $\widetilde\varphi$ is a constant rescaling of the
 Bryant--Salamon structure and is AC with rate $-3$.

 \item[(ii)] If $x_1,\widehat x_1>0$ and $x_1\neq\widehat x_1$, then
 $\widetilde\varphi$ is AC with rate $-3$. 

 \item[(iii)] If exactly one of $x_1,\widehat x_1$ is zero,
 then $\widetilde\varphi$ is AC with rate $-2$.

\end{enumerate}
\end{prop}
\begin{proof}
Recall from the proof of Theorem~\ref{thm:main} that $0<z<u$, and that both $S/u$ and $S'+zS''/2$ tend to $e^{\Phi_0}-\alpha'(x_1-\widehat x_1)>0$ as $u\to\infty$.
Then,
\[
 \frac{A_1^2}{B_1^2}
 =\frac{z}{2S} \left( S'+\frac{zS''}{2} \right)
 \sim \frac{z}{2u}.
\]
It follows that
\[
 \frac{\mathrm d}{\mathrm du}(\sqrt u\,z)
 =\sqrt u\left(z'+\frac{z}{2u}\right)
 \sim \sqrt{u}.
\]
Integration gives $\sqrt u\,z=\frac23u^{3/2}+o(u^{3/2})$.
Thus $z/u\to2/3$ and hence $A_1^2/B_1^2\to1/3$.

Since $\Phi$ is bounded, $B_1^2=e^{-\Phi}S$ is comparable to $u$.
Thus both $A_1$ and $B_1$ tend to infinity. As $x$ and $\widehat x$
are bounded, taking limits in \eqref{eq:Abianchi-dilaton-odes}
and \eqref{eq:Bbianchi-dilaton-odes} gives
$\lim_{t \rightarrow \infty} \dot A_1 =1/3$, 
$\lim_{t \rightarrow \infty} \dot B_1 =1/ \sqrt3$.
Consequently $A_1(t)\sim t/3$, $B_1(t)\sim t/\sqrt3$ and $u$ is
comparable to $t^2$. 
It follows from \eqref{eq:heterotic-instantons-u} that if either $x$ or $\widehat x$ has non-zero initial parameter, then it tends to $2/3$.

\medskip\noindent
\emph{(i) Suppose $x_1=\widehat x_1$.}
By Remark \ref{rmk:x1x10}, we have $x=\widehat x$, $\Phi=\Phi_0$, and $H=0$, and $\widetilde\varphi$ is a constant rescaling of the Bryant--Salamon structure, which is known to have AC rate $-3$.

\medskip\noindent
\emph{(ii)/(iii) Suppose at least one of $x_1, \widehat x_1$ is positive and $x_1\neq\widehat x_1$.}

To determine the rates, observe that equation \eqref{eq:heterotic-instantons-u}
gives
\[
 x-\widehat x
 =\frac{(x_1-\widehat x_1)z}{(1+x_1u)(1+\widehat x_1u)}
=
\begin{cases}
O(t^{-2}) & \text{in case~(ii)},\\
O(1) & \text{in case~(iii)}.
\end{cases}
\]
Using this difference in \eqref{eq:Abianchi-dilaton-odes} and the coclosed condition shows that the derivative of $B_1(B_1^2-3A_1^2)$ is $O(|x-\widehat x|)$.
Integrating, dividing by $B_1^3$ and using \eqref{eq:Abianchi-dilaton-odes} again gives
\[
 \left|\frac{A_1^2}{B_1^2}-\frac13\right|
 +\left|\dot A_1-\frac13\right|
 =
 \begin{cases}
  O(t^{-3}) & \text{in case~(ii)},\\
  O(t^{-2}) & \text{in case~(iii)}.
 \end{cases}
\]
Similarly, factoring out $x-\widehat x$ in \eqref{eq:Phibianchi-dilaton-odes}
gives that $\Phi$ has a finite limit $\Phi_\infty$ and
\[
 \Phi-\Phi_\infty=
 \begin{cases}
  O(t^{-4}) & \text{in case~(ii)},\\
  O(t^{-2}) & \text{in case~(iii)}.
 \end{cases}
\]

Finally, take $r=3e^{\Phi_\infty/2}A_1(t)$, which is strictly
increasing for large $t$ and satisfies $r\sim e^{\Phi_\infty/2}t$.
Let $\Psi$ be the identification given by the inverse of
this change of variable and the identity on the principal orbits. 
Since $\widetilde\varphi=e^{3\Phi/2}\varphi$ and $\varphi_C$
have the same expression in their respective coframes,
\[
 \left|\Psi^*\widetilde\varphi-\varphi_C\right|_{g_C}
 =O\left(
 \left|\frac{A_1^2}{B_1^2}-\frac13\right|
 +\left|\dot A_1-\frac13\right|+|\Phi-\Phi_\infty|
 \right).
\]
Differentiating the system and using the coclosed condition shows inductively that each $t$-derivative improves the decay of the three errors above by one power of $t^{-1}$. Since $\dot r$ tends to a positive constant, the homogeneity
of the cone coframe then gives, for every $k\geq0$,
\[
 \left|\nabla_{g_C}^{\,k}
  \left(\Psi^*\widetilde\varphi-\varphi_C\right)\right|_{g_C}
 =
 \begin{cases}
  O(r^{-3-k}) & \text{in cases~(i) and~(ii)},\\
  O(r^{-2-k}) & \text{in case~(iii)}.
 \end{cases}
 \qedhere
\]
\end{proof}

Putting the results of this section together, we get the following theorem.

\begin{theorem}
Let $M=\mathbb R^4\times S^3$ with its standard
$\SU(2)^3$-action, and fix $\alpha'>0$.
There is a family of invariant solutions of the heterotic
$G_2$ system, parametrized by
$
 b_0>0, \Phi_0\in\mathbb R,
 x_1,\widehat x_1\geq0.
$
Here $b_0$ is a scale parameter for the singular orbit, $\Phi_0$ is the value of the dilaton there, and $x_1,\widehat x_1$ are the parameters of the gauge and tangent instanton connections. Their maximal extensions satisfy the following classification.
\begin{enumerate}
 \item[(i)] If
 $
  \alpha'e^{-\Phi_0}(x_1-\widehat x_1)<1,
 $
 the local solution extends to a smooth complete solution on  $M$. Its dilaton is bounded and converges to a finite limit.  The $G_2$-structure is asymptotically conical to the  torsion-free Bryant--Salamon cone over the standard nearly  K\"ahler manifold $S^3\times S^3$, with rate $-3$ when both instanton  parameters are positive or both vanish, and rate $-2$ when  exactly one vanishes.
 \item[(ii)] If
 $
  x_1=\frac{e^{\Phi_0}}{\alpha'},
 \widehat x_1=0,
 $
 the local solution also extends to a smooth complete solution  on $M$. This solution is not asymptotically conical and its  dilaton is unbounded below. 
 \item[(iii)] If
 $
  \alpha'e^{-\Phi_0}(x_1-\widehat x_1)>1,
 $
 or if
 $
  \alpha'e^{-\Phi_0}(x_1-\widehat x_1)=1 $ and $ \widehat x_1>0,
 $
 the maximal solution is incomplete.
\end{enumerate}
\end{theorem}

\subsection{Concentration along the singular orbit}
\label{subsec:heterotic-concentration}

We are also interested in the case when $x_1, \widehat x_1 \rightarrow \infty$. In \cite[Theorem 4.14]{Alo23} we saw that when we leave the background $G_2$-structure fixed and take $x_1 \rightarrow \infty$, the connections $\theta^{x_1}$ on the bundle $P_1$ converge on every compact subset of $(\R^4 \setminus \{ 0 \}) \times S^3$ to a certain connection on the bundle $P_\mathrm{id}$, which is explicit and was denoted by $\theta_0$ (assuming it is bounded).
Similarly, when $\widehat x_1 \rightarrow \infty$ the corresponding connections $\theta^{\widehat x_1}$ also converge to $\theta_0$.
Since \(P_{\mathrm{id}}\) is topologically trivial, the associated vector bundle \(P_{\mathrm{id}}\times_\rho\mathbb R^7\) is also trivial, and the construction of Section \ref{subsec:tangent-instanton} gives a smooth metric connection $\Theta_0$ on the tangent bundle induced by $\theta_0$. 
We can adapt the expression of $\theta_0$ from \cite{Alo23} to our notation and write
$$
\theta_0 = x^\infty \left( \sum_{i=1}^3 T_i \otimes \eta_i^+ \right),
\quad x^\infty =\frac{z(u)}{u}=1 -\dfrac{t^2}{8b_0^2}+ O(t^4).
$$

In the next corollary we see that choosing the instantons $\theta_0, \Theta_0$ leads to a solution of the heterotic $G_2$ system with Bryant--Salamon metric.

\begin{cor}\label{cor:Pidsol}
The limiting instantons $\theta_0$ and $\Theta_0$ give a smooth
complete solution of the heterotic $G_2$ system on
$\R^4\times S^3$ with constant dilaton and Bryant--Salamon $G_2$-structure.
\end{cor}
\begin{proof}
Since $x= \widehat x= x^\infty$, equation \eqref{eq:complete-solution-H} gives $H \equiv 0$.
Consequently, the dilaton is constant and the metric equations reduce to the torsion-free equations, giving the Bryant--Salamon structure.
\end{proof}

We now let $x_1,\widehat x_1\to\infty$ in the family of solutions of
Theorem~\ref{thm:main} and study under which conditions the solutions converge to one of the solutions of the last corollary. In this case the background $G_2$-structure varies.

\begin{prop}\label{prop:AC-limit}
Fix $\alpha'>0$, $b_0>0$ and $\Phi_0\in\R$. Consider a sequence of
solutions of Theorem~\ref{thm:main} such that $x_1,\widehat x_1\to\infty$ and 
$$
- \infty < \lim_{x_1,\widehat x_1\to\infty}  (x_1-\widehat x_1)<e^{\Phi_0}/\alpha'.
$$
On compact subsets of $(\R^4\setminus\{0\})\times S^3$ the solutions
converge smoothly, up to gauge for the connections, to a solution
of the preceding corollary with constant dilaton
\begin{equation}\label{eq:AC-iterated-dilaton}
 \lim_{x_1,\widehat x_1\to\infty}\Phi(t)
 =\Phi_0+\frac12\log\!\left(
 1-\alpha'e^{-\Phi_0}\lim_{x_1,\widehat x_1\to\infty}
 (x_1-\widehat x_1)\right),\qquad t>0.
\end{equation}
\end{prop}

\begin{proof}
We first work in the variable $u$ and then show that we can take limits at fixed $t>0$. As $x_1,\widehat x_1\to\infty$ along the sequence, $x_1/\widehat x_1\to1$ and hence
\[
 \left|\log\frac{1+x_1u}{1+\widehat x_1u}\right|
 \leq\left|\log\frac{x_1}{\widehat x_1}\right|\longrightarrow0.
\]
By \eqref{eq:heterotic-explicit-S}, $S$ converges locally uniformly on $[0,\infty)$ to
\[
\lim_{x_1,\widehat x_1\to\infty}S(u)
=e^{\Phi_0}b_0^2+ \left[e^{\Phi_0}-\alpha'
\lim_{x_1,\widehat x_1\to\infty}(x_1-\widehat x_1)\right] u.
\]
The convergence is smooth for $u>0$.
We may also take the limit $x_1,\widehat x_1\to\infty$ in the expressions of $S', S''$ and get
$$
\lim_{x_1,\widehat x_1\to\infty} S'(u) = e^{\Phi_0} - \alpha' \lim_{x_1,\widehat x_1\to\infty}(x_1 -\widehat x_1), \quad \lim_{x_1,\widehat x_1\to\infty} u S''(u) = 0, \quad u>0.
$$
In particular, $S'$ and $uS''$ are uniformly bounded.
Since $0<z<u$, \eqref{eq:heterotic-scalar-reduction} gives 
\[
|z'-1| \leq \frac{u}{4S(0)} \left(2|S'|+u|S''|\right).
\]
Then $z'=1+O(u)$ and $z(u)/u=1+O(u)$ uniformly near zero. We can also show that $z$ converges locally uniformly, by observing that $(z\sqrt S)'=\sqrt S-z^2S''/4\sqrt S$ and integrating from zero, using dominated convergence.
Putting everything together and integrating the first equation in \eqref{eq:heterotic-reconstruction} we get
\[
\begin{aligned}
 \Phi
 &=\Phi_0 +\frac12\log\frac{2S'(u)+z(u)S''(u)}{2e^{\Phi_0}}
 -\frac14\int_0^u\frac{z(s)S''(s)}{S(s)}\,\mathrm ds \\
 &\longrightarrow \Phi_0+\frac12\log\!\left(
 1-\alpha'e^{-\Phi_0}\lim_{x_1,\widehat x_1\to\infty}
 (x_1-\widehat x_1)\right).
\end{aligned}
\]

We now return to $t$. The preceding estimates and the equality in \eqref{eq:dtdu} give $dt/du=O(u^{-1/2})$ uniformly near zero, and hence $t=O(u^{1/2})$, so $x_1 u(t) \longrightarrow \infty$ for fixed $t>0$. 
We observe that $x(t)$ and $\widehat x(t)$ have a common limit
along this sequence, and
\begin{equation}\label{eq:AC-iterated-instantons}
 \lim_{t\downarrow0}\lim_{x_1,\widehat x_1\to\infty}x(t)
 =\lim_{t\downarrow0}\lim_{x_1,\widehat x_1\to\infty}\widehat x(t)
 =1.
\end{equation}
Indeed,
\[
0\leq x^\infty(t)-x(t) \leq\frac{1}{1+x_1u(t)} \longrightarrow 0,
\]
and similarly for $\widehat x$.
It follows from the third equation in \eqref{eq:heterotic-reconstruction} that $u(t)$ has a positive limit for fixed $t>0$, so 
we conclude that $x^\infty(t)$ has a limit, and both $x(t)$ and $\widehat x(t)$ have this same limit. 
Since the limit of $u(t)$ tends to zero as $t\downarrow0$, we obtain \eqref{eq:AC-iterated-instantons}.

The convergence of $x,\widehat x$ is smooth for $t>0$, as is that of
$A_1,B_1$ by \eqref{eq:heterotic-reconstruction} and $B_1^2=e^{-\Phi}S$. Moreover, the limiting functions $A_1,B_1$ extend continuously to $t=0$ with \(A_1(0)=0\) and \(B_1(0)>0\).
The limiting instantons are $\theta_0, \Theta_0$ and the limiting $A_1,B_1$ satisfy the torsion-free equations. Therefore, we get a solution of Corollary \ref{cor:Pidsol}.
\end{proof}

We observe that if $x_1-\widehat x_1$ has a non-zero limit, the constant in \eqref{eq:AC-iterated-dilaton} differs from the common value $\Phi_0$ at zero. Although the limiting solution extends smoothly across the singular orbit, the dilatons fail to converge uniformly in any neighbourhood of this orbit.

\begin{prop}\label{prop:AC-currents}
For the sequence in Proposition~\ref{prop:AC-limit},
each of the four-forms
\[
 \frac{\alpha'}4\operatorname{tr}(F_\theta\wedge F_\theta),
 \qquad
 \frac{\alpha'}4\operatorname{tr}(R_\Theta\wedge R_\Theta)
\]
converges as a current on $\R^4\times S^3$ to
$\frac{\alpha'}4\operatorname{tr}(F_{\theta_0}\wedge F_{\theta_0})$
plus $4\pi^2\alpha'$ times the current of integration over
$\{0\}\times S^3$.
\end{prop}

\begin{proof}
We first show that both curvature terms of the Bianchi identity concentrate along the associative submanifold $\{0\}\times S^3$ with weight $4\pi^2\alpha'$. 
Fix $q\in S^3$ and take a normal three-sphere of radius $t$ centred at $(0,q)$
in the fibre $\R^4\times\{q\}$, oriented by $\eta_{123}^+$. By the proof of
Proposition~\ref{prop:bianchi-dilaton}, for $t>0$ we had 
\[
 \frac{\alpha'}4\operatorname{tr}(F_\theta\wedge F_\theta)
 =\mathrm d\!\left[2\alpha'x^2
 \bigl((3-2x)\eta_{123}^++\eta_{ijk}\bigr)\right].
\]
Since $\eta_i^-$ vanishes there and $\eta_{123}^+$ has integral $2\pi^2$, the integral of the displayed primitive over the sphere is 
\[
 4\pi^2\alpha' x(t)^2(3-2x(t)).
\]
As the sphere shrinks, this tends to zero for each solution since $\lim_{t \rightarrow 0} x(t)=0$. If instead we first let $x_1,\widehat x_1\to\infty$ at fixed $t>0$ and then let $t \rightarrow0$, it tends to $4\pi^2\alpha'$ by \eqref{eq:AC-iterated-instantons}. This argument also applies to the tangent connection. 

To see the convergence as currents, we test against a smooth compactly supported three-form and work in polar coordinates
\[
[0,\infty)\times S^3\times S^3\longrightarrow\R^4\times S^3,
\qquad(t,p,q)\longmapsto(tp,q).
\]
Integrating by parts gives no boundary contribution at \(t=0\), since \(x(0)=\widehat x(0)=0\). Since the two primitives are uniformly bounded in these coordinates, we may pass to the limit by dominated convergence. Integrating by parts again, we obtain a boundary contribution since \(x^\infty(0)=1\). The restriction of the pulled-back test form to \(t=0\) is the pullback of its restriction to the singular orbit, so the fibre integral computed above gives the desired weight.

Thus each curvature term in the Bianchi identity converges as a current to \(\frac{\alpha'}4\operatorname{tr}(F_{\theta_0}\wedge F_{\theta_0})\) plus \(4\pi^2\alpha'\) times the current of integration over the singular orbit.
\end{proof}

This is similar to the local models for the IIB system of Foscolo and Garc\'ia-Fern\'andez \cite[Sections~3.1--3.2]{FGF26}, where a holomorphic curve of weight one contributes $4\pi^2\alpha'$ times its current of integration to $\mathrm dH$. Here the two contributions enter the Bianchi identity with opposite signs, so they cancel and $\mathrm dH\to0$ as currents on $\R^4\times S^3$.

\section{\texorpdfstring{$\SU(2)^2\times\U(1)$-invariant \texorpdfstring{$G_2$}{G2}-structures and \texorpdfstring{$G_2$}{G2}-instantons}{SU(2)2 x U(1)-invariant G2}}
\label{sec:U1-background}

We also want to study solutions of the heterotic $G_2$ system on $\R^4 \times S^3$ with asymptotically locally conical (ALC) behaviour.
To that end, in Section \ref{subsec:U1-ALC-backgrounds} we will restrict to the members of the family of coclosed $G_2$-structures of Theorem \ref{thm:4.9} that give ALC manifolds.
First, we will need an additional $\U(1)$-symmetry, i.e.\ the $G_2$-structures will be $\SU(2)^2\times\U(1)$-invariant. Then, we impose boundary conditions at the limit $t \rightarrow \infty$. 
In Section \ref{subsec:U1-local}, we review the construction of $\SU(2)^2\times\U(1)$-invariant $G_2$-instantons in a neighbourhood of the singular orbit, following \cite[Section 5]{Alo23}.
Finally, in Section \ref{subsec:U1-global} we describe which of the local instantons extend globally and with bounded curvature. Unlike in the AC case, this study was not undertaken in \cite{Alo23}, and therefore substantial work needs to be done.

\subsection{ALC members of the coclosed family}
\label{subsec:U1-ALC-backgrounds}

If we impose $A_2=A_3$ in Theorem \ref{thm:4.9}, we get $B_2=B_3$. 
Indeed, interchanging $B_2$ and $B_3$ preserves the coclosed equations and the initial conditions at the singular orbit, so by uniqueness in Theorem~\ref{thm:4.9}, $B_2=B_3$.
In this case, the $G_2$-structures are $\SU(2)^2\times\U(1)$-invariant. Identifying $\mathbb{R}^4\times S^3$ with $\mathbb{H}\times\SU(2)$, the action is given by
\[
 (a_1,a_2,e^{i\theta})\cdot(p,q)
 = (a_1p e^{-i\theta},\,a_1q\bar a_2),
\]
where $\U(1)=\{e^{i\theta}:\theta\in\mathbb{R}\}$ is the circle of unit quaternions corresponding to the first direction. This action has cohomogeneity one, with group diagram
\[
 \SU(2)^2\times\U(1)
 \ \supset\ \Delta_{1,2}\SU(2)\times\U(1)
 \ \supset\ \Delta_{1,2,3}\U(1).
\]

The coclosed equations with this symmetry are
\begin{align}
 (A_2^2B_2^2)^{\cdot}
 &=A_1(A_2^2-B_2^2)+2A_2B_1B_2,
 \label{eq:U1-coclosed-1}\\
 (A_1A_2B_1B_2)^{\cdot}
 &=A_1(A_2^2+B_2^2).
 \label{eq:U1-coclosed-2}
\end{align}

We want to highlight two well-known examples of $G_2$-metrics that appear in this setting: the BGGG metric and the $\mathbb{B}_7$ family which contains it.

\begin{ex}[BGGG metric]
The metric constructed by Brandhuber--Gomis--Gubser--Gukov
\cite{Brandhuber01} is an explicit $G_2$-metric with the symmetry above.
In particular, the corresponding $G_2$-structure is a member of the family of Theorem \ref{thm:4.9}. 
We describe it in our notation; see also \cite[Section~2.2.2]{Lotay17}.

Fix $b_0>0$ and introduce a radial coordinate $s\in[b_0,\infty)$,
related to radial arclength $t$ by
\[
 t(s)=\frac12\int_{b_0}^{s}
 \sqrt{\frac{9u^2-b_0^2}{u^2-b_0^2}}\,du.
\]
If we take the following functions
\[
\begin{aligned}
 A_1(s)
 &=2b_0\sqrt{\frac{s^2-b_0^2}{9s^2-b_0^2}},
 &\qquad
 A_2(s)
 &=\frac12\sqrt{(3s+b_0)(s-b_0)},\\
 B_1(s)
 &=s,
 &
 B_2(s)
 &=\frac12\sqrt{(3s-b_0)(s+b_0)},
\end{aligned}
\]
we get a torsion-free $G_2$-structure
with the following metric, which we will call the BGGG metric:
\[
 g_{\mathrm{BGGG}}
 =dt^2+4\sum_{i=1}^3
 \left(
 A_i^2\,\eta_i^+\otimes\eta_i^+
 +B_i^2\,\eta_i^-\otimes\eta_i^-
 \right).
\]
Moreover, its coefficients satisfy
\[
 \lim_{t \rightarrow \infty} A_1(t)=\frac{2b_0}{3},\qquad
 \lim_{t \rightarrow \infty} \frac{A_2(t)}{t}=\lim_{t \rightarrow \infty} \frac{B_2(t)}{t} =\frac1{\sqrt3},\qquad
 \lim_{t \rightarrow \infty} \frac{B_1(t)}{t}= \frac23.
\]
It is ALC, with asymptotic model a circle bundle over the
Calabi--Yau cone over $S^2\times S^3$.
Varying $b_0$ changes only the overall scale of the metric.
\end{ex}

\begin{ex}[$\mathbb B_7$ family]\label{ex:B7}
The family of torsion-free $G_2$-structures known as the  $\mathbb B_7$ family also has the above symmetry. 
The $\mathbb B_7$ family was predicted by Brandhuber--Gomis--Gubser--Gukov \cite{Brandhuber01}, and its existence was proved by Bogoyavlenskaya \cite{Bogoyavlenskaya13}.
For each \(b_0>0\), its ALC members form a one-parameter family of complete metrics on $\mathbb R^4\times S^3$, parametrized by $\ell= \lim_{t \rightarrow \infty} A_1$; see \cite[Theorem B]{FHN21}.
With this notation, the circumference of the asymptotic circle is $4 \pi \ell$.
We do not know explicitly the general member of this family, but we describe its asymptotic behaviour:
\[
 \lim_{t \rightarrow \infty} A_1(t)=\ell,\qquad
 \lim_{t \rightarrow \infty} \frac{A_2(t)}{t}=\lim_{t \rightarrow \infty} \frac{B_2(t)}{t} =\frac1{\sqrt3},\qquad
 \lim_{t \rightarrow \infty} \frac{B_1(t)}{t}= \frac23.
\]
The asymptotic model is also a circle bundle over the 
Calabi--Yau cone over $S^2\times S^3$.

We can also describe this ALC one-parameter family around the singular orbit, by instead using the parameter $a_{1,3} < -1/24b_0^2$. 
Then, the functions have expansions
\[
\begin{aligned}
 A_1(t)&=\frac t2+a_{1,3}t^3+O(t^5),\\
 A_2(t)&=\frac t2-
 \left(\frac1{16b_0^2}+\frac{a_{1,3}}2\right)t^3+O(t^5),\\
 B_1(t)&=b_0+\frac{t^2}{4b_0}+O(t^4),\\
 B_2(t)&=b_0+\frac{t^2}{4b_0}+O(t^4).
\end{aligned}
\]
The BGGG metric is the member of the family with
$$
\ell= \dfrac{2b_0}{3},
$$
or alternatively with $a_{1,3}=-7/48b_0^2$.
The Bryant--Salamon AC metric appears as a member of the $\mathbb{B}_7$ family in the limit $\ell \rightarrow \infty$, or alternatively taking $a_{1,3}=-1/24b_0^2$.
\end{ex}

\begin{remark}
Foscolo, Haskins and Nordström \cite{FHN21} constructed further families of complete $\SU(2)^2\times\U(1)$-invariant $G_2$-metrics on non-compact manifolds. 
These families are indexed by coprime positive integers $m\leq n$.
The singular orbit is now $S^2\times S^3$, and the principal orbits
are finite cyclic quotients of $S^3\times S^3$. 
As in the \(\mathbb B_7\) case, for each pair \((m,n)\) the complete metrics constructed in this family form, up to scale, a one-parameter family. Its members are ALC except at one endpoint, where the metric is AC.
\end{remark}

Assuming the limits in \eqref{ALClimits} exist and are positive, the following proposition gives necessary relations among them imposed by coclosedness.

\begin{prop}\label{thm:U1-ALC-backgrounds}
Suppose that the following limits exist and are positive:
\begin{equation}\label{ALClimits}
 \lim_{t\to\infty} A_1 =\ell,\qquad
 \lim_{t\to\infty} \frac{A_2}{t}= a,\qquad
 \lim_{t\to\infty} \frac{B_1}{t}= b,\qquad
 \lim_{t\to\infty} \frac{B_2}{t}= c.
\end{equation}
Then the coclosed equations give
\begin{equation}\label{eq:U1-ALC-slope-relations}
 b=2ac,\qquad a^{-2}+c^{-2}=6.
\end{equation}
In particular, $a>1/\sqrt6$, and 
\[
 c=\frac{a}{\sqrt{6a^2-1}},\qquad b=\frac{2a^2}{\sqrt{6a^2-1}}.
\]
\end{prop}

\begin{proof}
Set $D_1=A_2^2B_2^2$ and $D_2=A_1A_2B_1B_2$. The coclosed equations are
\begin{equation}\label{eq:U1-ALC-product-equations}
 \dot D_1=A_1(A_2^2-B_2^2)+2A_2B_1B_2,\qquad
 \dot D_2=A_1(A_2^2+B_2^2).
\end{equation}
If the four limits exist, these identities give
\[
\lim_{t\to\infty}\frac{\dot D_1}{t^3}=2abc,
\qquad
\lim_{t\to\infty}\frac{\dot D_2}{t^2}=\ell(a^2+c^2).
\]
Integrating and comparing with $\lim_{t\to\infty}  D_1/t^4 = a^2c^2$ and
$\lim_{t\to\infty} D_2/t^3 = \ell abc$ gives \eqref{eq:U1-ALC-slope-relations}.
\end{proof}

Up to homothety, we may normalize either $b_0$ or $\ell$ to be $1$.
Indeed, under $g\mapsto\lambda^2g$, both $b_0$ and $\ell$ are
multiplied by $\lambda$, while $a,b,c$ are unchanged. 

\begin{remark}
The closed equations give additional restrictions
\begin{equation}\label{ALCclosed}
 2abc=b^2+c^2-a^2,\qquad 2abc=a^2+b^2-c^2;
\end{equation}
see \cite[Section 2.1.1]{ST24}, with the first and third directions interchanged. Thus, for the torsion-free ALC members of the $\mathbb B_7$ family, $a=c$, and \eqref{eq:U1-ALC-slope-relations} gives $a=c=1/ \sqrt3$, $b=2/3$, as we saw in Example \ref{ex:B7}.

In Section \ref{sec:ALCsols}, we will construct solutions to the heterotic $G_2$ system with the limits \eqref{ALClimits}.
The flux and dilaton terms in the Bianchi identity equations will tend to zero, so \eqref{ALCclosed} will also hold at leading order. 
Therefore, $a,b,c$ will agree with those of the $\mathbb{B}_7$ family.
\end{remark}

From now on, we assume that the limits in \eqref{ALClimits} exist and are positive.

\subsection{Local solutions}\label{subsec:U1-local}

We review the construction of local solutions of the $G_2$-instanton equation with $\SU(2)^2\times\U(1)$-symmetry, which follows from \cite[Section 5]{Alo23}. In particular, these connections generalize the $\SU(2)^2\times\U(1)$-invariant $G_2$-instantons of \cite{Lotay17} (which saw further study in \cite{ST24}) to the coclosed background.

\begin{prop}\label{prop:U1-equations}
Let $\theta$ be an $\SU(2)^2\times\U(1)$-invariant
$G_2$-instanton with gauge group $\SU(2)$. Up to an invariant gauge transformation, there is a standard basis $\{T_1,T_2,T_3\}$ of $\mathfrak{su}(2)$ in which
\begin{equation}\label{eq:U1-connection}
\begin{aligned}
 \theta={}&A_1g^+T_1\otimes\eta_1^+
 +A_2f^+\left(T_2\otimes\eta_2^++T_3\otimes\eta_3^+\right)\\
 &+B_1g^-T_1\otimes\eta_1^-
 +B_2f^-\left(T_2\otimes\eta_2^-+T_3\otimes\eta_3^-\right),
\end{aligned}
\end{equation}
where $f^\pm,g^\pm$ are real functions of $t$ satisfying
\begin{align}
 \dot g^++F_1g^+
   &=(f^-)^2-(f^+)^2,\label{eq:U1-full-1}\\
 \dot f^++F_2f^+
   &=g^-f^--g^+f^+,\label{eq:U1-full-2}\\
 \dot g^-+
 \left(\frac{\dot B_1}{B_1}+\frac{2B_1}{A_2B_2}\right)g^-
   &=2f^+f^-,\label{eq:U1-full-3}\\
 \dot f^-+
 \left(\frac{\dot B_2}{B_2}+\frac{B_2}{A_2B_1}
                         +\frac{1}{A_1}\right)f^-
   &=g^+f^-+g^-f^+,\label{eq:U1-full-4}
\end{align}
with
\begin{equation}\label{eq:U1-F}
 F_1=\frac{\dot A_1}{A_1}+\frac{A_1}{B_2^2}-\frac{A_1}{A_2^2},
 \qquad
 F_2=\frac{\dot A_2}{A_2}+\frac{A_2}{B_1B_2}-\frac{1}{A_1}.
\end{equation}
Conversely, every solution of
\eqref{eq:U1-full-1}--\eqref{eq:U1-full-4} defines such an instanton
on its interval of definition by \eqref{eq:U1-connection}.
\end{prop}

\begin{proof}
The invariant ansatz \eqref{eq:U1-connection} is the one in 
\cite[Proposition 6]{Lotay17} in the notation above.
Substituting $A_2=A_3$, $B_2=B_3$, $f_1^\pm=g^\pm$ and $f_2^\pm=f_3^\pm=f^\pm$ into \cite[Proposition 5.1]{Alo23} gives \eqref{eq:U1-full-1}--\eqref{eq:U1-full-4}.
\end{proof}

This agrees with the notation of \cite{ST24}, but the roles of $f^\pm$
and $g^\pm$ are interchanged in \cite{Lotay17}.

The next lemma gives the conditions for the connection to extend
smoothly over the singular orbit on $P_1$.

\begin{lemma}\cite[Lemma 5]{Lotay17}
\label{lem:U1-extension}
The connection \eqref{eq:U1-connection} extends smoothly over the
singular orbit on $P_1$ if and only if $f^+,g^+$ are smooth odd
functions, $f^-,g^-$ are smooth even functions, and
\begin{equation}\label{eq:U1-boundary}
\begin{aligned}
 f^+(t)&=f_1^+t+O(t^3),& g^+(t)&=g_1^+t+O(t^3),\\
 f^-(t)&=f_2^-t^2+O(t^4),& g^-(t)&=g_2^-t^2+O(t^4).
\end{aligned}
\end{equation}
\end{lemma}

The existence of local solutions was already shown in \cite[Proposition 5.3]{Alo23}. We record its specialization in the present notation.

\begin{prop}\label{prop:U1-local}
For every $(f_1^+,g_1^+)\in\mathbb R^2$, there is a unique
local solution of \eqref{eq:U1-full-1}--\eqref{eq:U1-full-4}
satisfying the smoothness conditions of Lemma~\ref{lem:U1-extension}
with these prescribed positive-component coefficients. It has
$f^-=g^-=0$, and $f^+,g^+$ solve
\begin{equation}\label{eq:U1-reduced}
\begin{cases}
 \dot f^++F_2f^+=-f^+g^+,\\
 \dot g^++F_1g^+=-(f^+)^2.
\end{cases}
\end{equation}
The associated connections form a two-parameter family of smooth
$\SU(2)^2\times\U(1)$-invariant $G_2$-instantons
on $P_1$ near the singular orbit.
\end{prop}

\subsection{The parameter space of global instantons}
\label{subsec:U1-global}

Fix a coclosed structure satisfying \eqref{ALClimits}. We determine
which of the local instantons on $P_1$ extend over the whole
manifold with bounded curvature. 
Since on $P_1$ we have $f^-=g^-=0$, from now on we write
\[
 g:=A_1g^+,\qquad f:=A_2f^+.
\]
Thus the connection is
\begin{equation}\label{eq:U1-global-connection}
 \theta=gT_1\otimes\eta_1^+
 +f\left(T_2\otimes\eta_2^++T_3\otimes\eta_3^+\right),
\end{equation}
and the instanton equations become
\begin{align}
 \dot g&=A_1\left(\frac1{A_2^2}-\frac1{B_2^2}\right)g
             -\frac{A_1}{A_2^2}f^2,
             \label{eq:U1-product-g}\\
 \dot f&=\left(\frac{1-g}{A_1}-\frac{A_2}{B_1B_2}\right)f.
             \label{eq:U1-product-f}
\end{align}
We keep the initial parameters $(f_1^+, g_1^+)$ from Proposition~\ref{prop:U1-local}, but rename them to $(f_1,g_1)$ for simplicity:
\begin{equation}\label{eq:U1-rescaled-initial-values}
 g(t)=\frac{g_1}{2}t^2+O(t^4),\qquad
 f(t)=\frac{f_1}{2}t^2+O(t^4).
\end{equation}
We denote
\begin{equation}\label{eq:U1-parameter-domain}
 \mathcal D_\varphi=\left\{(f_1,g_1)\in\mathbb R^2:
 \begin{array}{l}
 \text{the corresponding instanton extends to all }t\geq0\\
 \text{and has bounded curvature}
 \end{array}\right\}.
\end{equation}
We will show that, for each fixed \(g_1\) above a certain threshold, the admissible values of \(f_1\) form a closed interval centered at zero. At and below this threshold, only the Abelian solution is admissible.
This study generalizes the one in \cite{ST24} for the ALC members of the $\mathbb{B}_7$ family.

The strategy of the proof is the following. We start by quickly observing that when $f_1=0$, instantons are Abelian, and $(0, g_1)$ lies in $\mathcal{D}_\varphi$ for all $g_1 \in \R$. For the case $f_1 \neq 0$, we begin by proving three lemmas.
The first one compares two solutions on the same background.
The second gives a criterion for belonging to $\mathcal{D}_\varphi$, which is that $g$ remains positive through its maximal interval of existence in $t>0$. We also observe that in that case, the limit of $g$ at infinity is greater than or equal to one. 
In fact, the boundary behaviour at infinity of $g$ is another way of understanding the parameter space of global instantons, by considering the $g$-parameter to be the limit at infinity. 
This ``shooting from infinity'' technique was explored in \cite{ST24}.
The third lemma tells us that the set of parameters in $\mathcal D_\varphi$ for which the limit of $g$ is greater than one is open.

\begin{remark}\label{rmk:U1-reducible}
When $f_1=0$, uniqueness gives $f=0$, and
\eqref{eq:U1-product-g} is linear. Its solution with $g_1=1$ is
\begin{equation}\label{eq:U1-abelian-function}
 g^0(t)=\frac{t^2}{2}\exp\left(
 \int_0^t\left[
 A_1(s)\left(\frac1{A_2(s)^2}-\frac1{B_2(s)^2}\right)
 -\frac2s\right]\,\mathrm ds\right).
\end{equation}
The integrand is smooth and odd at zero, so $g^0=t^2/2+O(t^4)$. For every
$g_1\in\mathbb R$, the connection
\begin{equation}\label{eq:U1-reducible-connection}
 \theta=g_1g^0T_1\otimes\eta_1^+
\end{equation}
is a smooth global reducible instanton.

Moreover,
\[
 \frac{\dot g^0}{g^0}
 =A_1\left(\frac1{A_2^2}-\frac1{B_2^2}\right)=O(t^{-2})
\]
at infinity. Hence $g^0$ has a finite positive limit, and these
connections satisfy $|F_\theta|=O(t^{-2})$.
In particular, $\{0\}\times\mathbb R\subset\mathcal D_\varphi$.
On the corresponding conformally coclosed backgrounds, this
family includes the Abelian instantons used in
\cite[Section III.B]{HY14}.
For this reason, we pursue an extensive study of instantons with $f_1>0$.
\end{remark}

Integrating the equation for $f$ and using the equation for
$g^0$ to differentiate $g/g^0$ gives 
\begin{align}
 f(t)&=\frac{f_1t^2}{2}\exp\left(
 \int_0^t\left[
 \frac{1-g(s)}{A_1(s)}-\frac{A_2(s)}{B_1(s)B_2(s)}
 -\frac2s\right]\,\mathrm ds\right),
 \label{eq:U1-integrated-f2}\\
 \frac{g(t)}{g^0(t)}
 &=g_1-\int_0^t
 \frac{A_1(s)f(s)^2}{A_2(s)^2g^0(s)}\,\mathrm ds.
 \label{eq:U1-integrated-f1}
\end{align}
The first identity shows that $f$ keeps the sign of $f_1$. Since there is a symmetry $f\mapsto-f$, if $f_1 \neq 0$, we will study the case $f_1>0$, i.e.\ $f>0$, while the case $f_1<0$ will follow by symmetry.
In fact, the two signs of $f_1$ are related by a constant gauge transformation fixing $T_1$ and sending $T_2,T_3$ to $-T_2,-T_3$.

\begin{lemma}\label{lem:U1-comparison}
Let $(f,g)$ and $(\widetilde f,\widetilde g)$ be two distinct solutions with
\[
 0<\widetilde f_1\leq f_1,\qquad
 \widetilde g_1\geq g_1.
\]
Then \(\widetilde f(t)<f(t)\) and \(\widetilde g(t)>g(t)\) for every \(t>0\) for which both solutions exist.
\end{lemma}

\begin{proof}
As $t$ goes to $0$, $\widetilde f/f\to\widetilde f_1/f_1\leq1$
and $(\widetilde g-g)/g^0\to\widetilde g_1-g_1\geq0$. 
We also see that equations \eqref{eq:U1-integrated-f2}--\eqref{eq:U1-integrated-f1} give 
\[
 \frac{d}{dt}\log\frac{\widetilde f}{f}
   =-\frac{\widetilde g-g}{A_1},\qquad
 \frac{d}{dt}\left(\frac{\widetilde g-g}{g^0}\right)
   =\frac{A_1}{A_2^2g^0}(f^2-\widetilde f^2).
\]
If $\widetilde f_1<f_1$, the second identity gives
$\widetilde g>g$ near zero; if $\widetilde g_1>g_1$, the
first gives $\widetilde f<f$ near zero. In either case both
inequalities persist: while $\widetilde f<f$, the difference
$(\widetilde g-g)/g^0$ is strictly increasing, and while
$\widetilde g>g$, the quotient $\widetilde f/f$ is decreasing.
\end{proof}

\begin{lemma}\label{lem:U1-positive-solutions}
Suppose $f_1\ne0$. The corresponding solution belongs to
$\mathcal D_\varphi$ if and only if $g>0$ throughout its maximal
interval of existence in $t>0$. In that case,
\begin{equation}\label{eq:U1-necessary-conditions}
 g_1>p_*:=\frac1{\displaystyle\lim_{t\to\infty}g^0(t)},
 \qquad g_\infty :=\lim_{t\to\infty}g(t)\geq1,
\end{equation}
it is irreducible, and the curvature tends to zero.
\end{lemma}

\begin{proof}
Suppose first that $g>0$. From \eqref{eq:U1-integrated-f1},
\[
 0<g\leq g_1g^0.
\]
This bounds $g$, while \eqref{eq:U1-integrated-f2} bounds $f$
on each finite interval. Thus the solution exists for all
$t\geq0$.

The positive decreasing function $g/g^0$ has a limit, and
\eqref{eq:U1-integrated-f1} gives
\[
 \int_1^\infty\frac{f(t)^2}{A_2(t)^2}\,\mathrm dt<\infty,
\]
since $A_1/g^0$ tends to a positive constant.
The coefficient in \eqref{eq:U1-product-f} is bounded at
infinity. Consequently $f(s)$ and $f(t)$ are comparable for
$s\in[t,t+1]$, with constants independent of large $t$.
The same is true of $A_2(s)$ and $A_2(t)$, because $A_2(t)/t$
has a positive limit. Hence
\[
 \frac{f(t)^2}{A_2(t)^2}
 \leq C\int_t^{t+1}\frac{f(s)^2}{A_2(s)^2}\,\mathrm ds
 \longrightarrow0.
\]

The function $g$ has a finite limit, $g_\infty$, since both $g/g^0$ and $g^0$ do. 
If $g_\infty <1$, the coefficient in \eqref{eq:U1-product-f} would tend to $(1-g_\infty) \ell^{-1} >0$. 
Then $f$ would grow exponentially, contradicting the preceding
integrability. Thus $g_\infty \geq1$. Taking limits in \eqref{eq:U1-integrated-f1} now gives 
\begin{equation}\label{eq:U1-total-decrease}
 \int_0^\infty\frac{A_1f^2}{A_2^2g^0}\,\mathrm dt
 =g_1-p_*\lim_{t\to\infty}g(t)
 \leq g_1-p_*.
\end{equation}
The integral is strictly positive, so $g_1>p_*$.

The curvature of $\theta$ is then
\[
\begin{aligned}
 F_\theta
 ={}& T_1\otimes\bigl(
       \dot g\,dt\wedge\eta_1^+
       +2(f^2-g)\,\eta_2^+\wedge\eta_3^+
       -2g\,\eta_2^-\wedge\eta_3^-\bigr)\\
 &+T_2\otimes\bigl(
       \dot f\,dt\wedge\eta_2^+
       +2f(g-1)\,\eta_3^+\wedge\eta_1^+
       -2f\,\eta_3^-\wedge\eta_1^-\bigr)\\
 &+T_3\otimes\bigl(
       \dot f\,dt\wedge\eta_3^+
       +2f(g-1)\,\eta_1^+\wedge\eta_2^+
       -2f\,\eta_1^-\wedge\eta_2^-\bigr).
\end{aligned}
\]
Since $dt$, $2A_i\eta_i^+$ and $2B_i\eta_i^-$ form an
orthonormal coframe, the corresponding scalar coefficients are,
up to fixed factors,
\[
 \frac{\dot g}{A_1},\quad \frac{\dot f}{A_2},\quad
 \frac{f^2-g}{A_2^2},\quad \frac{f(g-1)}{A_1A_2},\quad
 \frac{g}{B_2^2},\quad \frac{f}{B_1B_2}.
\]
The bounds just proved and
\eqref{eq:U1-product-g}--\eqref{eq:U1-product-f} show that all
these quantities tend to zero. Smoothness near the singular
orbit then gives bounded curvature on the whole manifold.

Conversely, suppose $g$ becomes non-positive. The strictly
decreasing ratio $g/g^0$ then becomes negative. 
If the solution is global, $g$ is bounded above by a negative constant for all sufficiently large $t$, and so equation~\eqref{eq:U1-product-f} forces exponential growth of $f$. Since $A_1$ tends to a positive constant and $A_2$ grows linearly, the curvature component $f(g-1)/(A_1A_2)$ is unbounded. Such a solution cannot belong to $\mathcal D_\varphi$. 
\end{proof}

\begin{lemma}\label{lem:U1-openness}
The set of parameters in $\mathcal D_\varphi$ for which $g_\infty>1$ is open in $\mathbb R^2$.
\end{lemma}

\begin{proof}
Fix a solution $(f,g)$ whose initial parameters lie in $\mathcal D_\varphi$ and for which $g_\infty>1$. We may choose
\[
 p_*<p< p_* g_\infty =\lim_{t\to\infty}\frac{g(t)}{g^0(t)}.
\] 
For every sufficiently large \(T\), we have \(pg^0(t)>1\) for all \(t\geq T\).
Thus, as long as $g/g^0\geq p$, we get $g \geq pg^0 >1$ and so equation~\eqref{eq:U1-product-f} gives $|f(t)|\leq|f(T)|$ for $t\geq T$. 
By \eqref{eq:U1-integrated-f1}, the decrease of $g/g^0$ on such an interval is at most 
\[
 |f(T)|^2\int_T^\infty\frac{A_1}{A_2^2g^0}\,\mathrm dt.
\]
The integral tends to zero by \eqref{ALClimits}. 
We may choose \(T\) sufficiently large so that
\[
|f(T)|^2\int_T^\infty\frac{A_1}{A_2^2g^0}\,\mathrm dt
<\frac{g(T)}{g^0(T)}-p.
\]
This strict inequality persists for nearby initial parameters by continuous dependence up to $T$.
For each such solution $(\widetilde f, \widetilde g)$, $\widetilde g/g^0$ cannot reach $p$: doing so
would require a decrease larger than the bound. 
Since \(\widetilde g/g^0\) is non-increasing, we conclude that \(\widetilde g/g^0>p\) throughout the maximal interval of existence in \(t>0\). 
In particular, \(\widetilde g>0\), so the preceding lemma and the Abelian case give membership in \(\mathcal D_\varphi\). Taking limits yields \(\widetilde g_\infty\geq p/p_*>1\), as required.
\end{proof}

We can now prove the characterization of the parameter space of global instantons. We also see that, for $g_1>p_*$, the boundary is identified with $g_\infty =1$, and the interior with $g_\infty >1$.

\begin{theorem}\label{thm:U1-global}
Suppose \eqref{ALClimits} holds. There is a continuous strictly
increasing function $b_\varphi:[p_*,\infty)\to[0,\infty)$,
with $b_\varphi(p_*)=0$, such that
\begin{equation}\label{eq:U1-global-domain}
 \mathcal D_\varphi=(\{0\}\times\mathbb R)\ \cup\
 \left\{(f_1,g_1):g_1>p_*,\
              0<|f_1|\leq b_\varphi(g_1)\right\}.
\end{equation}
The corresponding connections \eqref{eq:U1-global-connection}
are smooth global invariant $G_2$-instantons with bounded
curvature, and are irreducible precisely when $f_1\ne0$.
For $g_1>p_*$, $g_\infty>1$ if
$|f_1|<b_\varphi(g_1)$ and $g_\infty=1$ if
$|f_1|=b_\varphi(g_1)$.
\end{theorem}

\begin{proof}

First, we will show that $\mathcal D_\varphi$ is given by \eqref{eq:U1-global-domain}.
We already know by Remark~\ref{rmk:U1-reducible} that the Abelian axis is admissible, and Lemma~\ref{lem:U1-positive-solutions} excludes non-Abelian solutions in $\mathcal D_\varphi$ when $g_1\leq p_*$. 
It remains to show that for a fixed $g_1> p_*$, and non-zero $f_1$, $(f_1, g_1) \in \mathcal D_\varphi$ if and only if $f_1$ is in an interval with closed upper end.

We start by observing
that $\mathcal D_\varphi$ is closed. Indeed, if $(f_1, g_1) \notin \mathcal D_\varphi$ then $f_1\ne0$, and Lemma~\ref{lem:U1-positive-solutions} gives a positive time at which $g\leq0$. At a zero of $g$ we have $\dot g=-A_1f^2/A_2^2<0$, so $g<0$ at some finite time. By continuous dependence this also holds for nearby initial parameters, which can be taken to have $f_1\ne0$. They too lie outside $\mathcal D_\varphi$.

Fix $g_1>p_*$. The Abelian solution $g=g_1g^0$ has
$g_\infty=g_1/p_*>1$. 
By Lemma~\ref{lem:U1-openness}, for all sufficiently small positive $f_1$, $(f_1, g_1) \in \mathcal D_\varphi$. 
If one positive value is admissible, every smaller positive value is also admissible by Lemma \ref{lem:U1-comparison}, so the admissible values of $f_1$ form an interval starting at zero. 
Now define
\[
 b_\varphi(g_1)
 =\sup\{f_1>0:(f_1,g_1)\in\mathcal D_\varphi\}.
\]
We first show that this supremum is finite.
Indeed, fix $p>p_*$. For admissible
solutions with $p_*<g_1\leq p$ and $f_1>0$, we have
$g\leq pg^0$. Substituting this in \eqref{eq:U1-integrated-f2}
gives $f(t)\geq c f_1$ on $[1,2]$, with $c>0$ depending
only on $p$ and the background. Hence \eqref{eq:U1-total-decrease}
gives
\begin{equation}\label{eq:U1-boundary-upper-bound}
 c'(f_1)^2
 \leq\int_1^2\frac{A_1f^2}{A_2^2g^0}\,\mathrm dt
 \leq g_1-p_*
\end{equation}
for some $c'>0$ with the same dependence. 
By closedness, the endpoint is attained.
Second, we study the value of the endpoint $g_\infty$.
For $g_1 > p_*$, recall from Lemma~\ref{lem:U1-positive-solutions} that $g_\infty \geq1$. For a point in $\mathcal D_\varphi$ with $g_\infty >1$, by Lemma \ref{lem:U1-openness}, such a point lies in the interior, so $|f_1|<b_\varphi(g_1)$. Conversely, if $0<|f_1|<b_\varphi(g_1)$, taking $\widetilde f_1 \in (|f_1|, b_\varphi(g_1))$ and keeping $g_1$ fixed, by the proof in Lemma \ref{lem:U1-comparison}, \((g-\widetilde g)/g^0\) is positive and increasing, so
we get a solution with $g_\infty > \widetilde g_\infty \geq 1$.

Finally, we prove that $b_\varphi$ is strictly increasing and continuous.
Start at an endpoint and increase $g_1$ while keeping $f_1=b_\varphi(g_1)$ fixed. 
The proof of Lemma \ref{lem:U1-comparison} gives a positive global solution with $\lim_{t \rightarrow \infty} (\widetilde g-g)/g^0 >0$, hence $\widetilde g_ \infty > g_\infty \geq 1$. 

Openness in Lemma \ref{lem:U1-openness} then allows $f_1$ to increase as well. This proves that $b_\varphi$ is strictly increasing. 
For continuity at $p>p_*$, take positive numbers on either side
of $b_\varphi(p)$. The smaller one remains admissible when
$g_1$ varies near $p$, by openness in Lemma \ref{lem:U1-openness}.
The larger one remains inadmissible, by closedness of
$\mathcal D_\varphi$. Thus $b_\varphi(g_1)$ stays between the
two numbers, proving continuity at $p$. 
Estimate \eqref{eq:U1-boundary-upper-bound} gives $\lim_{p \rightarrow p_*} b_\varphi(p)=0$, so we set $b_\varphi(p_*)=0$. 

\end{proof}

We note that the last sentence of the theorem essentially says that a pair of initial data is in the interior of $\mathcal D_\varphi$ if and only if $g_\infty >1$.

\begin{center}
\begin{figure}
\begin{tikzpicture}[x=1cm,y=1cm,font=\small,>=stealth]
  \def\rightbranch{(0,1.05) .. controls (.78,1.30) and
                   (1.72,2.28) .. (2.80,4.42)}
  \def\leftback{(-2.80,4.42) .. controls (-1.72,2.28) and
                (-.78,1.30) .. (0,1.05)}

  \path[pattern={Lines[angle=48,distance=4pt,line width=.17pt]}]
    \rightbranch -- \leftback -- cycle;
  \draw[line width=.85pt] \rightbranch coordinate[pos=.78] (right);
  \draw[line width=.85pt] \leftback coordinate[pos=.29] (left);

  \draw[->,thin] (-4.05,0) -- (4.10,0) node[right] {$f_1$};
  \draw[<->,line width=.95pt] (0,-1.03) -- (0,4.90)
    node[above] {$g_1$};
  \fill (0,1.05) circle[radius=1.6pt]
    node[below left=2pt] {$(0,p_*)$};

  \node[fill=white,inner sep=2pt] at (1.00,3.55) {$g_\infty>1$};
  \draw[thin] (left) -- (-2.62,2.54)
    node[left,inner sep=2pt] {$g_\infty=1$};
  \draw[thin] (right) -- (2.65,2.86)
    node[right,inner sep=2pt] {$f_1=b_\varphi(g_1)$};
  \draw[thin] (0,-.63) -- (.78,-.63)
    node[right,inner sep=2pt] {Abelian instantons};
\end{tikzpicture}
\caption{The space $\mathcal{D}_\varphi$ of initial parameters yielding an $\SU(2)^2 \times \U(1)$-invariant $G_2$-instanton with bounded curvature on the equivariantly trivial $\SU(2)$-bundle.}
\end{figure}
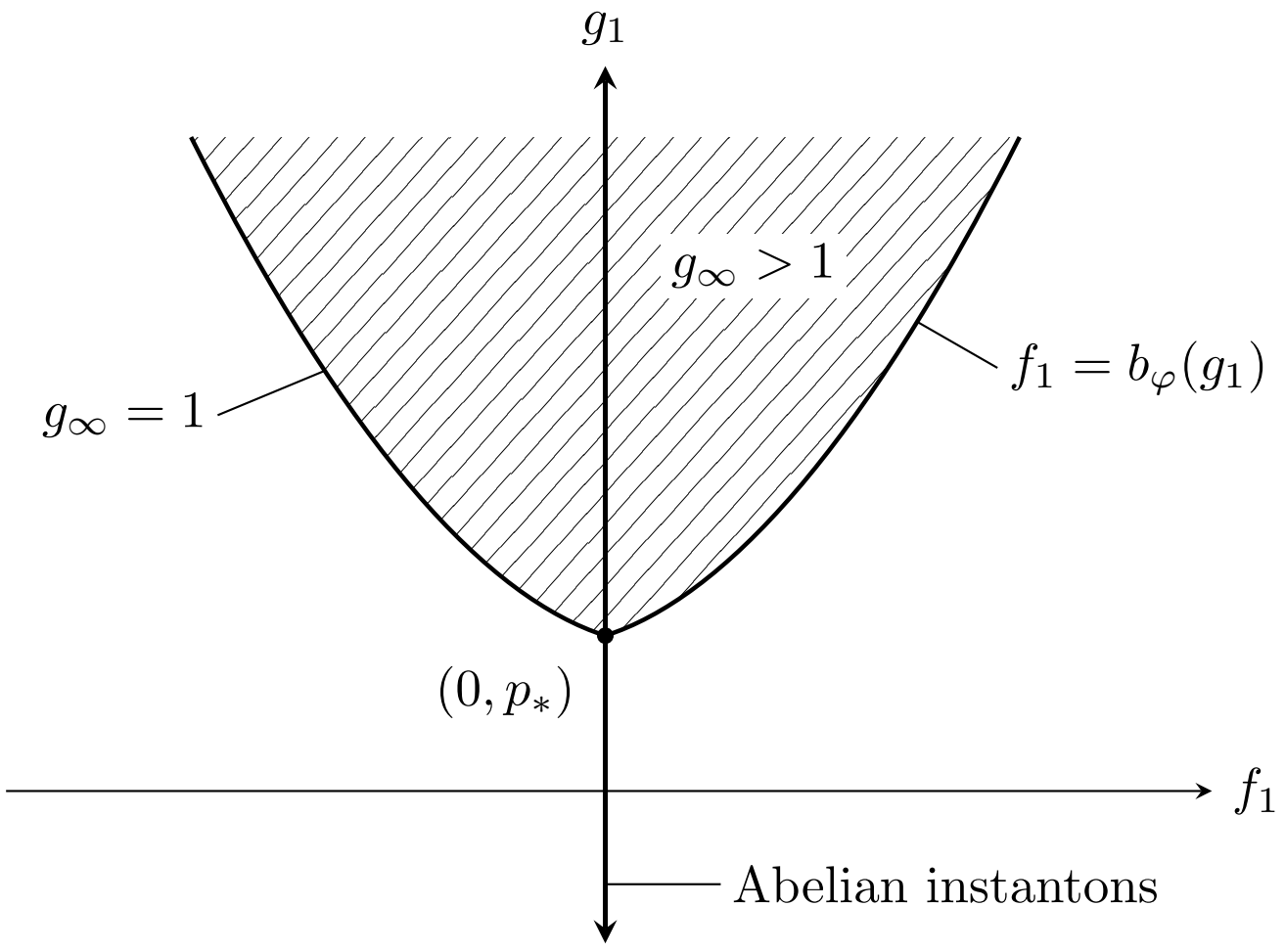
\end{center}

\begin{remark}\label{rmk:U1-B7-domain}
For torsion-free ALC members of the $\mathbb B_7$ family,
$g^0=2A_1^2$, so
\begin{equation}\label{eq:U1-B7-threshold}
 p_*=\frac1{2\ell^2}.
\end{equation}
We thus recover the domain described in \cite[Theorem 3.12]{ST24}
\begin{equation}\label{eq:U1-B7-domain}
 \mathcal D_\varphi=(\{0\}\times\mathbb R)
 \ \cup\
 \left\{(f_1,g_1):g_1>\frac1{2\ell^2},
             \ 0<|f_1|\leq b_\varphi(g_1)\right\}.
\end{equation}
The solutions in the strict interior of this domain will supply reference instantons for the construction of solutions to the heterotic $G_2$ system in the next section.

For the BGGG metric, 
denoting its parameter domain by $\mathcal D_{BGGG}$ and its boundary function by $b_{BGGG}$, we get
\begin{equation}\label{eq:U1-BGGG-domain}
 \mathcal D_{BGGG}=(\{0\}\times\mathbb R)
 \ \cup\
 \left\{(f_1,g_1):g_1>\frac9{8b_0^2},
             \ 0<|f_1|\leq b_{BGGG}(g_1)\right\}.
\end{equation}
\end{remark}

\section{ALC solutions of the heterotic \texorpdfstring{$G_2$}{G2} system} 
\label{sec:ALCsols}

In this section, we construct smooth complete solutions of the heterotic $G_2$ system on $\mathbb R^4\times S^3$ with $\SU(2)^2\times\U(1)$-symmetry.
We recall from the previous section that this symmetry implies $A_2=A_3$ and $B_2=B_3$, so a solution of the heterotic $G_2$ system will be described by the metric functions $A_1, A_2, B_1, B_2$, connections on the trivial bundle $P_1$
\begin{align}
 \theta={}&gT_1\otimes\eta_1^+
 +f(T_2\otimes\eta_2^++T_3\otimes\eta_3^+),
 \label{eq:U1-heterotic-connections}\\
 \widehat\theta={}&\widehat gT_1\otimes\eta_1^+
 +\widehat f(T_2\otimes\eta_2^++T_3\otimes\eta_3^+),
 \nonumber
\end{align}
or equivalently the connection coefficients $f,g, \widehat f, \widehat g$,
and the dilaton $\Phi$.
As before, we induce $\Theta$ from $\widehat\theta$ using the quaternionic representation of Section~\ref{subsec:tangent-instanton}, 
and the conformal rescaling
$\widetilde\varphi=e^{3\Phi/2}\varphi$ gives the $G_2$-structure on $\mathbb R^4\times S^3$.

The section is organized as follows.
We first write the equations coming from the Bianchi identity and solve them near the singular orbit in Sections \ref{sec:U1-eqns} and \ref{sec:U1-local}.
In Section \ref{subsec:U1-heterotic-global} we prove complete global existence when the initial data of the local solutions stays sufficiently close to a reference solution. For this reference solution we choose an ALC member of the $\mathbb{B}_7$ family $\varphi$ and instantons with initial parameters in the interior of $\mathcal D_\varphi$.
The dilatons of the constructed global solutions have finite limits, and, together with the limits of $A_1, g, \widehat g$, they depend continuously on the initial data. On the other hand, the limits of $A_2/t, B_1/t, B_2/t$ agree with those of the reference solution.
Moreover, the global solutions found are also ALC.

\subsection{Reduction of the Bianchi identity}\label{sec:U1-eqns}

The invariant expression for $\varphi$ also gives
$d\varphi\wedge\varphi=0$. Hence $\lambda=0$, and the flux is
\begin{equation}\label{eq:U1-heterotic-flux}
 H=-e^\Phi*
       \left(d\varphi-\frac12\dot\Phi\,dt\wedge\varphi\right).
\end{equation}
The conformal coclosure equation and the two instanton equations
are then satisfied once the coclosed equations \eqref{eq:U1-ALC-product-equations} and \eqref{eq:U1-product-g}--\eqref{eq:U1-product-f} hold for both pairs $f,g$ and $\widehat f, \widehat g$.

Write $H_0,H_1,H_2$ for the coefficients of the flux in the invariant basis, so that
\begin{equation}\label{eq:U1-flux-components}
 \begin{aligned}
 H={}&H_0\eta_{123}^+
 +H_1\eta_1^+\wedge\eta_2^-\wedge\eta_3^-\\
 &+H_2\left(\eta_2^+\wedge\eta_3^-\wedge\eta_1^-
          +\eta_3^+\wedge\eta_1^-\wedge\eta_2^-\right).
 \end{aligned}
\end{equation}

\begin{prop}\label{prop:U1-heterotic-reduction}
For smooth fields extending over the singular orbit on $P_1$,
the heterotic system in the above ansatz is equivalent to the
instanton equations \eqref{eq:U1-product-g}--\eqref{eq:U1-product-f}, their hatted version, and the five equations
\begin{align}
 \dot\Phi={}&e^{-\Phi}
 \left(-\frac{H_0}{16A_1A_2^2}
       +\frac{H_1}{16A_1B_2^2}
       +\frac{H_2}{8A_2B_1B_2}\right),
 \label{eq:U1-heterotic-Phi}\\
 \dot A_1={}&\frac{A_1^2}{2}
       \left(\frac1{A_2^2}-\frac1{B_2^2}\right)
       -\frac{A_1}2\dot\Phi
       +e^{-\Phi}
        \left(-\frac{H_0}{16A_2^2}
              +\frac{H_1}{16B_2^2}\right),
 \label{eq:U1-heterotic-A1}\\
 \dot A_2={}&\frac{B_1^2+B_2^2-A_2^2}{2B_1B_2}
       -\frac{A_1}{2A_2}-\frac{A_2}2\dot\Phi
       +e^{-\Phi}
        \left(-\frac{H_0}{16A_1A_2}
              +\frac{H_2}{16B_1B_2}\right),
 \label{eq:U1-heterotic-A2}\\
 \dot B_1={}&\frac{A_2^2+B_2^2-B_1^2}{A_2B_2}
       -\frac{B_1}2\dot\Phi
       +e^{-\Phi}\frac{H_2}{8A_2B_2},
 \label{eq:U1-heterotic-B1}\\
 \dot B_2={}&\frac{A_2^2+B_1^2-B_2^2}{2A_2B_1}
       +\frac{A_1}{2B_2}-\frac{B_2}2\dot\Phi
       +e^{-\Phi}
        \left(\frac{H_1}{16A_1B_2}
              +\frac{H_2}{16A_2B_1}\right),
 \label{eq:U1-heterotic-B2}
\end{align}
where
\begin{align}
 H_1&=2\alpha'\bigl(g^2-\widehat g^2\bigr),
 \label{eq:U1-source-1}\\
 H_2&=2\alpha'\bigl(f^2-\widehat f^2\bigr),
 \label{eq:U1-source-2}\\
 H_0&=H_1+2H_2-4\alpha'\bigl(gf^2-\widehat g\widehat f^2\bigr).
 \label{eq:U1-source-0}
\end{align}
The equations imply that $\varphi$ is coclosed. No additional
integration constant occurs in the flux.
\end{prop}

\begin{proof}
The curvature formula of \cite[Lemma 3.2]{Alo23}, with the trace
fixed above, gives
\begin{align*}
 \frac{\alpha'}4\operatorname{tr}(F_\theta\wedge F_\theta)
 =2\alpha' d\Bigl[&
 \bigl(g^2+2f^2
            -2gf^2\bigr)\eta_{123}^+
 +g^2\eta_1^+\wedge\eta_2^-\wedge\eta_3^-\\
 &+f^2
   \bigl(\eta_2^+\wedge\eta_3^-\wedge\eta_1^-
        +\eta_3^+\wedge\eta_1^-\wedge\eta_2^-\bigr)\Bigr].
\end{align*}
Similarly, the term corresponding to the tangent connection has the same expression but with hatted functions.
Subtracting these expressions proves that the difference between
the geometric flux \eqref{eq:U1-heterotic-flux} and
\eqref{eq:U1-flux-components}, with coefficients
\eqref{eq:U1-source-1}--\eqref{eq:U1-source-0}, is closed.

The $dt$ components of its exterior derivative make all three
coefficients constant. The Maurer--Cartan equations then make
the constants equal. The coefficient of $\eta_{123}^+$ must
vanish at the singular orbit because $A_1$ and $A_2$ vanish linearly
and the flux has bounded norm there. Thus all
three constants are zero.

For the flux, direct calculation gives
\begin{align*}
 e^{-\Phi}H_0
 &=8A_1A_2^2\left(
     \frac{\dot B_1}{B_1}+2\frac{\dot B_2}{B_2}
     -\frac{A_1}{B_2^2}-\frac{2A_2}{B_1B_2}
     -\frac12\dot\Phi\right),\\
 e^{-\Phi}H_1
 &=8A_1B_2^2\left(
     -2\frac{\dot A_2}{A_2}-\frac{\dot B_1}{B_1}
     -\frac{A_1}{A_2^2}+\frac{2B_2}{A_2B_1}
     +\frac12\dot\Phi\right),\\
 e^{-\Phi}H_2
 &=8A_2B_1B_2\left(
     -\frac{\dot A_1}{A_1}-\frac{\dot A_2}{A_2}
     -\frac{\dot B_2}{B_2}+\frac{B_1}{A_2B_2}
     +\frac12\dot\Phi\right).
\end{align*}
Together with the coclosed equations \eqref{eq:U1-ALC-product-equations}, these are five linear equations for
$\dot A_1$, $\dot A_2$, $\dot B_1$, $\dot B_2$, $\dot\Phi$.
Solving them gives \eqref{eq:U1-heterotic-Phi}--\eqref{eq:U1-heterotic-B2}. 
\end{proof}

\begin{remark}\label{rmk:torsionfree}
If \(f=\widehat f\) and \(g=\widehat g\), 
the equations \eqref{eq:U1-heterotic-Phi}--\eqref{eq:U1-heterotic-B2} reduce to $\Phi= \Phi_0$ and the torsion-free equations for \(A_i,B_i\) (see \cite[Section 2.2]{Lotay17} for the derivation of those equations).
If, in addition, \(a_{1,3}<-1/ 24b_0^2\), then the background metric extends to the complete ALC member of the \(\mathbb B_7\) family determined by \(b_0\) and \(a_{1,3}\).
\end{remark}

\subsection{Smooth solutions near the singular orbit}\label{sec:U1-local}

We retain the initial parameters $f_1,g_1$ from
Section~\ref{subsec:U1-global}.

\begin{prop}\label{prop:U1-heterotic-local}
Fix $\alpha'>0$, $b_0>0$, $\Phi_0,a_{1,3}\in\mathbb R$ and
$f_1,g_1,\widehat f_1,\widehat g_1\in\mathbb R$.
There is a unique smooth local solution of
Proposition~\ref{prop:U1-heterotic-reduction} with
\begin{gather*}
 A_i=\frac t2+a_{i,3}t^3+O(t^5),\qquad
 B_i(0)=b_0,\qquad \Phi(0)=\Phi_0,\qquad i=1,2,\\
 f=\frac{f_1}2t^2+O(t^4),\qquad
 g=\frac{g_1}2t^2+O(t^4),\\
 \widehat f=\frac{\widehat f_1}2t^2+O(t^4),\qquad
 \widehat g=\frac{\widehat g_1}2t^2+O(t^4).
\end{gather*}
Here $A_i$ are odd and all the other functions are even. The instanton
parameters determine the second derivative of the dilaton at the singular orbit through
\begin{equation}\label{eq:U1-heterotic-Phi-expansion}
 \ddot\Phi(0)=-\frac{\alpha'e^{-\Phi_0}}4
 \left((g_1)^2+2(f_1)^2
         -(\widehat g_1)^2-2(\widehat f_1)^2\right).
\end{equation}
Thus $\Phi(t)=\Phi_0+\tfrac12\ddot\Phi(0)t^2+O(t^4)$, and the
corresponding metric coefficients satisfy
\begin{align}
 a_{1,3}+2a_{2,3}
 &=-\frac1{8b_0^2}+\frac{\ddot\Phi(0)}4,
 \label{eq:U1-heterotic-cubic}\\
 B_i(t)&=b_0+\left(\frac1{4b_0}
       -\frac{b_0\ddot\Phi(0)}4\right)t^2+O(t^4).
 \label{eq:U1-heterotic-B-expansion}
\end{align}
The solution depends continuously on the initial parameters and
extends smoothly across the singular orbit.
\end{prop}

\begin{proof}
As in Section \ref{subsec:local}, we will use Malgrange's singular initial value theorem, but for the function $y=(y_1, \dots, y_9)$ we now describe. Set $\xi=t^2$ and, noting the parities of all the functions, we write
\[
\begin{gathered}
 A_2=t\,y_1(\xi),\qquad A_1=A_2+t^3y_2(\xi),\\
 B_2=y_3(\xi),\qquad B_1=B_2+t^2y_4(\xi),\qquad
 \Phi=y_5(\xi),\\
 g=\xi y_6(\xi),\qquad f=\xi y_7(\xi),\qquad
 \widehat g=\xi y_8(\xi),\qquad \widehat f=\xi y_9(\xi).
\end{gathered}
\]
Note that both $A_1/t$ and $A_2/t$ have the same initial value, and similarly for $B_1, B_2$, so we can define $y_2, y_4$ as above. They are introduced so that we can directly apply the singular initial value theorem. 
We then have $y_2(0) =a_{1,3}-a_{2,3}$, and 
since $\ddot{B}_1(0)=\ddot{B}_2(0)$ (see \cite[Lemma 4.7]{Alo22}), $y_4(0)=0$.

The equations of Proposition~\ref{prop:U1-heterotic-reduction} become
\[
 \frac{dy}{d\xi}=\frac1\xi M_{-1}(y)+N(\xi,y),
\]
where 
\[
M_{-1}(y)=
\begin{pmatrix}
  \tfrac14-\tfrac12y_1 &
  (\tfrac{3}{4y_1}-\tfrac32)y_2 &
  0 &
  -(\tfrac{3}{2y_1}+1)y_4 &
  0 &
  (\tfrac{1}{2y_1}-1) (y_6, y_7, y_8, y_9) 
\end{pmatrix}^T,
\]
and
$N$ is smooth in $\xi$ and $y$ near the initial point 
\[
 y_0=\left(\frac12,y_2(0),b_0,0,\Phi_0,
            \frac{g_1}{2},\frac{f_1}{2},
            \frac{\widehat g_1}{2},\frac{\widehat f_1}{2}\right).
\]
We have $M_{-1}(y_0)=0$, and
\[
\mathrm{d}_{y_0}M_{-1}=
\begin{pmatrix}
 -\tfrac12        & 0 & 0 &  0 & 0 & 0 & 0 & 0 & 0 \\
 -3y_2(0)         & 0 & 0 &  0 & 0 & 0 & 0 & 0 & 0 \\
  0               & 0 & 0 &  0 & 0 & 0 & 0 & 0 & 0 \\
  0               & 0 & 0 & -4 & 0 & 0 & 0 & 0 & 0 \\
  0               & 0 & 0 &  0 & 0 & 0 & 0 & 0 & 0 \\
 -g_1           & 0 & 0 &  0 & 0 & 0 & 0 & 0 & 0 \\
 -f_1           & 0 & 0 &  0 & 0 & 0 & 0 & 0 & 0 \\
 -\widehat g_1  & 0 & 0 &  0 & 0 & 0 & 0 & 0 & 0 \\
 -\widehat f_1  & 0 & 0 &  0 & 0 & 0 & 0 & 0 & 0
\end{pmatrix}.
\]
Hence $\mathrm{d}_{y_0}M_{-1}$ has eigenvalues $0, -1/2, -4$, so  $h\operatorname{Id}-\mathrm d_{y_0}M_{-1}$ is invertible for every positive integer $h$. By 
Theorem \ref{thm:4.7},
there is a unique smooth local solution depending continuously on the initial data. Returning to $t$ gives the required parities.

It remains to show \eqref{eq:U1-heterotic-Phi-expansion}--\eqref{eq:U1-heterotic-B-expansion}.
Since $H_0,H_1,H_2=O(t^4)$, $B_i(0)=b_0>0$ and $A_i=t/2+O(t^3)$, dividing \eqref{eq:U1-heterotic-Phi} by $t$ and taking the limit gives
\[
 \ddot\Phi(0)=-\frac{e^{-\Phi_0}}2\lim_{t\to0}\frac{H_0}{t^4}.
\]
Substituting the initial expansions of $f,g,\widehat f,\widehat g$
in \eqref{eq:U1-source-0} gives \eqref{eq:U1-heterotic-Phi-expansion}.
Similarly, comparing the coefficients of $t^2$ in the $A_2$ equation proves \eqref{eq:U1-heterotic-cubic}.
Finally, comparing the coefficients of $t$ in the $B_2$ equation gives
$\ddot{B}_2(0)/2=1/4b_0-b_0\ddot\Phi(0)/4$. Since both $B_i$ have this quadratic coefficient, we get \eqref{eq:U1-heterotic-B-expansion}. 
\end{proof}

\subsection{Global existence near the torsion-free family}
\label{subsec:U1-heterotic-global}

We start by proving a condition satisfied by all global solutions, and use it to obtain a necessary condition on the initial data when \(g_\infty,\widehat g_\infty>1\), similar to the one we got in Theorem \ref{thm:main}.

\begin{prop}\label{prop:U1-first-integral}
Every smooth solution of the coupled equations satisfies
\begin{equation}\label{eq:U1-first-integral}
 e^\Phi A_1^2+\frac{\alpha'}4
       \bigl((g-1)^2-(\widehat g-1)^2\bigr)
 =\frac{e^{\Phi_0}-\alpha'(g_1-\widehat g_1)}2\,g^0.
\end{equation}
Moreover, if $g_\infty, \widehat g_\infty >1$, we deduce that the initial parameters $\Phi_0, g_1, \widehat g_1$ satisfy
\begin{equation}\label{eq:U1-heterotic-necessary-parameter}
 \alpha'e^{-\Phi_0}(g_1-\widehat g_1)<1.
\end{equation}
\end{prop}
\begin{proof}
Differentiating the left-hand side of \eqref{eq:U1-first-integral}
using \eqref{eq:U1-heterotic-Phi}--\eqref{eq:U1-heterotic-A1}
and the two longitudinal instanton equations gives
$A_1(A_2^{-2}-B_2^{-2})$ times the same expression. 
Its ratio to $g^0$ is therefore constant, and the expansions at $t=0$ give the stated value.

If $g_\infty, \widehat g_\infty >1$, we can
choose a point where \(g+\widehat g=2\); such a point exists because the sum starts at zero and tends to a value greater than two. There the difference of squares vanishes, so evaluating \eqref{eq:U1-first-integral} at that point gives
\[
\frac{e^{\Phi_0}-\alpha'(g_1-\widehat g_1)}{2}
>0.
\]
\end{proof}

In the next theorem, we start with a reference solution where $A_1, A_2, B_1, B_2$ have the asymptotic behaviour of the ALC members of the $\mathbb{B}_7$ family. We will show that all local solutions with sufficiently nearby initial data also extend globally.

\begin{theorem}[Stability of solutions]
\label{thm:U1-heterotic-openness}
Fix $\alpha'>0$. Suppose a smooth solution is defined for all $t\geq0$, $g_\infty, \widehat g_\infty >1$, $ \lim_{t \rightarrow \infty} A_1 =\ell>0$, and
\begin{equation}\label{eq:ALCtorsionfree}
 \lim_{t \rightarrow \infty}\left(\frac{A_2}{t},\frac{B_1}{t},\frac{B_2}{t}\right)
 =\left(\frac1{\sqrt3},\frac23,\frac1{\sqrt3}\right).
\end{equation}
Then all sufficiently nearby smooth initial data of
Proposition~\ref{prop:U1-heterotic-local} give a global solution.
For every such solution, \eqref{eq:ALCtorsionfree} holds, while the limits $\ell,\Phi_\infty,g_\infty, \widehat g_\infty$ depend continuously on the initial data.
Both the induced metric and its conformal rescaling are complete, and the instantons have bounded curvature.
\end{theorem}

\begin{proof}
We divide this proof into three steps. The first step is to show that the dilaton has a finite limit.
On the given solution the coefficient of $f$ in \eqref{eq:U1-product-f} tends to $(1-g_\infty)\ell^{-1}<0$. Thus $f$ decays to 0 exponentially, as does $\widehat f$. 
Taking the limit in \eqref{eq:U1-first-integral} shows that $e^\Phi$ has a finite limit. 
If \(e^\Phi\to0\), the same limit and \eqref{eq:U1-heterotic-necessary-parameter} show that 
$
(g_\infty-\widehat g_\infty)(g_\infty+\widehat g_\infty-2)>0,
$ 
and hence $g_\infty> \widehat g_\infty$.
From the Bianchi identity equations and since $f$ decays exponentially, we deduce
\[
 \frac{d}{dt}(e^\Phi A_2^2)
 =e^\Phi\left(\frac{A_2(B_1^2+B_2^2-A_2^2)}{B_1B_2}-A_1\right)
   -\frac{H_0}{8A_1}+\frac{A_2H_2}{8B_1B_2}
 \longrightarrow -\dfrac{\alpha'}{4 \ell} (g_\infty^2-\widehat g_\infty^2)<0,
\]
while $e^\Phi A_2^2$ is positive for all $t>0$.
This is a contradiction, and hence \(\Phi\) has a finite limit, $\Phi_\infty$. 

The second step is to derive some uniform estimates near the limits of $A_1,\Phi,g,\widehat g$, $A_2/t, B_1/t, B_2/t$, on finite intervals around them.
Take compact intervals containing $\ell, \Phi_\infty, g_\infty, \widehat g_\infty$
in their interiors, with the interval for $A_1$ contained in $(0, \infty)$ and those for $g,\widehat g$ contained in $(1, \infty)$. Let 
$$
Z:=\left( \dfrac{A_2}{t},\dfrac{B_1}{t},\dfrac{B_2}{t} \right), \quad Z_\infty =\left(\frac1{\sqrt3},\frac23,\frac1{\sqrt3}\right).
$$ 
For a small $r_0>0$, take the box $|Z_i/(Z_\infty)_i-1|\le r_0$ for $i=1,2,3$.
In this box $A_2,B_1,B_2$ are bounded above and below by positive
multiples of $t$.
Once $|f|+|\widehat f|<1$, the flux coefficients are bounded and
the equations for $A_1,\Phi,g,\widehat g$ give
\begin{equation}\label{eq:U1-heterotic-tail-bound}
|\dot A_1|+|\dot\Phi|+|\dot g|+|\dot{\widehat g}|
\leq \dfrac{C}{t^2}
\end{equation}
while \(A_1,\Phi,g,\widehat g\) remain in the chosen intervals and \(Z\) remains in the box, for every nearby solution.
For the other three functions, use $t\dot Z_1=\dot A_2-Z_1$, and
similarly for $Z_2,Z_3$. We see that we can write
\begin{equation}\label{eq:U1-heterotic-normalized-flow}
 t\dot Z=F(Z)+O(t^{-1}),\qquad
 F(Z)=
 \begin{pmatrix}
  (Z_2^2+Z_3^2-Z_1^2)/(2Z_2Z_3)\\
  (Z_1^2+Z_3^2-Z_2^2)/(Z_1Z_3)\\
  (Z_1^2+Z_2^2-Z_3^2)/(2Z_1Z_2)
 \end{pmatrix}-Z,
\end{equation}
and $F(Z_\infty)=0$. Since the fractions are unchanged by common rescaling, $F((1+r)Z_\infty)=-rZ_\infty$ for every $r>0$.

Consider any smaller box of radius $0<r\le r_0$.
On its first upper face $Z_1=(1+r)(Z_\infty)_1$, the largest value of $F_1$ on this face is attained at the upper corner
$(1+r)Z_\infty$, where it is equal to $-r(Z_\infty)_1$. Similarly, on the first lower face the smallest value occurs at the lower corner, and the same argument applies to the other two fractions.
This means that $Z$ cannot escape from this box once it is inside for sufficiently large $t$. 
Moreover, 
uniformly for $r\le r_0$,
\[
 \frac{t\dot Z_i}{(Z_\infty)_i}\le -r+C/t
 \quad\text{on an upper face},\qquad
 \frac{t\dot Z_i}{(Z_\infty)_i}\ge r-C/t
 \quad\text{on a lower face}.
\]

The third step is to show that any nearby solution extends globally and to study its limit.
Choose $T$ on the given solution so large that $C/T<r_0$, that $Z(T)$
is strictly inside the box of radius $r_0$, that $|f(T)|+|\widehat f(T)|<1$, and the values of $A_1, \Phi, g, \widehat g$ at $T$ lie more than $C/T$ from their respective interval endpoints. 
Continuous dependence at the singular orbit and 
on compact intervals
gives these same strict inequalities for all sufficiently nearby initial data. Fix one of these nearby solutions. From now on the functions denote its components instead of those of the reference solution.
A first exit through a face is impossible, since the corresponding derivative points strictly inward there. A first exit through an interval endpoint is excluded by \eqref{eq:U1-heterotic-tail-bound}.
On every finite interval past $T$ all variables are therefore bounded and the metric coefficients stay bounded away from zero. The continuation theorem for the regular ODE gives existence for all $t\ge T$.

While the solution stays in the region of step two, define
$r(t):=\max_i|Z_i(t)/(Z_\infty)_i-1|$.
A coordinate realizing this maximum lies on a face of the box of radius
$r(t)$. 
Thus $t\dot r\le-r+C/t$ almost everywhere. 
Integrating $(tr)^{\cdot}\le C/t$ gives 
\[
 r(t)\le\frac{T r(T)+C\log(t/T)}{t}.
\]
In particular,
\begin{equation}\label{eq:ALCerrors}
Z-Z_\infty=O(t^{-\varepsilon}), \quad \text{for every }0< \varepsilon<1.
\end{equation}
Integrating \eqref{eq:U1-heterotic-tail-bound}
from $t$ to infinity gives limits for $A_1,\Phi,g,\widehat g$ with
uniform error at most $C/t$. Their limits belong to the chosen intervals,
so $\ell>0$ and $g_\infty,\widehat g_\infty>1$ persist. 
These four limits depend continuously on the initial data, since evaluation at each fixed time is continuous and this bound is uniform over the nearby solutions.

Finally, since $e^\Phi$ tends to a positive constant, both $g_\varphi$ and $e^\Phi g_\varphi$ have infinite radial length. Compactness of the orbits and smooth extension at $t = 0$ give completeness, and the instantons have bounded curvature by Theorem \ref{thm:U1-global}.
\end{proof}

Moreover, the solutions from the previous theorem are ALC. Their asymptotical circle-invariant $G_2$-structure $\varphi_{\mathrm{ALC}}$ is determined by 
\eqref{eq:G2 structure}--\eqref{eq:SU(3)structure}, with
\[
 A_1=e^{\Phi_\infty/2}\ell,\qquad
 A_2=A_3=B_2=B_3=\frac r{\sqrt3},\qquad B_1=\frac{2r}{3}.
\]
It is invariant under the right action of $\Delta\U(1)$ and induces the metric
\begin{equation}\label{eq:U1-heterotic-ALC-model}
 g_{\mathrm{ALC}}=dr^2+4e^{\Phi_\infty}\ell^2(\eta_1^+)^2
 +\frac{4r^2}{3}\sum_{i=2}^3
 \bigl((\eta_i^+)^2+(\eta_i^-)^2\bigr)
 +\frac{16r^2}{9}(\eta_1^-)^2.
\end{equation}

\begin{prop}\label{prop:U1-heterotic-asymptotics}
For every solution of Theorem~\ref{thm:U1-heterotic-openness},
the $G_2$-structure $\widetilde\varphi$ is asymptotically locally
conical with rate $-\varepsilon$ for every $0<\varepsilon<1$.
\end{prop}

\begin{proof}
Take $r=e^{\Phi_\infty/2}t$ and let $\Psi$ be the identification given by the inverse of this change of variable and the identity on the principal orbits. 
Since $\widetilde\varphi=e^{3\Phi/2}\varphi$ and $\varphi_{\mathrm{ALC}}$ have the same expression in their respective orthonormal coframes, 
\[
\left|\Psi^*\widetilde\varphi-\varphi_{\mathrm{ALC}}
\right|_{g_{\mathrm{ALC}}}
=O\left( |A_1-\ell|
+\left|\frac{A_2}{t}-\frac1{\sqrt3}\right|
+\left|\frac{B_1}{t}-\frac23\right|
+\left|\frac{B_2}{t}-\frac1{\sqrt3}\right|
+|\Phi-\Phi_\infty| \right).
\]
By equation \eqref{eq:ALCerrors} and integrating \eqref{eq:U1-heterotic-tail-bound}, these coefficients are therefore $O(r^{-\varepsilon})$ for every $0<\varepsilon<1$ or $O(r^{-1})$.

Since $F(Z_\infty)=0$ in \eqref{eq:U1-heterotic-normalized-flow} and $f,\widehat f$ decay exponentially, differentiating the system shows inductively that each radial derivative improves the decay of the summands above by one power of $r^{-1}$. 
To pass to covariant derivatives, consider a circle-invariant orthonormal frame for $g_{\mathrm{ALC}}$ formed by the radial and unit vertical vector fields and horizontal lifts scaled by $r^{-1}$. 
Since both $G_2$-structures are circle-invariant, the coefficients of $\Psi^*\widetilde\varphi-\varphi_{\mathrm{ALC}}$ in this frame are constant along the fibres.
The Lie brackets of the frame fields have coefficients which are sums of $r^{-1}$ and $r^{-2}$ times smooth functions on the base. By the Koszul formula, the same holds for the Levi-Civita connection coefficients. Since horizontal differentiation also contributes a factor of $r^{-1}$, it follows inductively that, for every $k\geq0$,
\[
 \left|\nabla_{g_{\mathrm{ALC}}}^{\,k}
 \bigl(\Psi^*\widetilde\varphi-\varphi_{\mathrm{ALC}}\bigr)
 \right|_{g_{\mathrm{ALC}}}
 =O(r^{-\varepsilon-k}).
 \qedhere
\]

\end{proof}

Finally, we apply Theorem \ref{thm:U1-heterotic-openness} to a chosen reference solution to get our final result.
Recall from Section~\ref{subsec:U1-ALC-backgrounds} that the ALC members of the $\mathbb{B}_7$ family satisfy the limits \eqref{eq:ALCtorsionfree} of the previous theorem. From Remark \ref{rmk:U1-B7-domain}, we see that
\[
 \operatorname{int}\mathcal D_{\varphi}
 =\left\{(f_1,g_1):g_1>\frac1{2 \ell^2},\quad
                 |f_1|<b_{\varphi}(g_1)\right\}.
\]
The next theorem shows that, starting from a diagonal pair whose instanton parameters lie in $\operatorname{int}\mathcal D_{\varphi}$, we can perturb the dilaton initial parameter $\Phi_0$, the cubic coefficient $a_{1,3}$ of the function $A_1$ and the four instanton parameters independently and still obtain a smooth complete ALC solution to the heterotic $G_2$ system. 

\begin{theorem}[Existence near the torsion-free family]
\label{thm:U1-heterotic-global}
Fix $\alpha'>0$ and $b_0>0$. Let $\varphi=\varphi(A_1, A_2, b_0)$ be
any torsion-free ALC member of the $\mathbb B_7$ family, and let $a_{1,3}$ be the cubic coefficient of $A_1$. 
For every $\Phi_0 \in \R$, $(f_1,g_1)\in\operatorname{int}\mathcal D_{\varphi}$,
there is an open neighbourhood of $(\Phi_0, a_{1,3}, f_1,g_1, f_1,g_1)$ in
$\mathbb R^6$ such that each initial point
in this neighbourhood gives a smooth complete invariant solution of the heterotic $G_2$ system with both induced metrics ALC and bounded dilaton.

For every $(\Phi_0, a_{1,3},f_1,g_1,\widehat f_1,\widehat g_1)$ in this neighbourhood satisfying
$
 (g_1)^2+2(f_1)^2
 \ne(\widehat g_1)^2+2(\widehat f_1)^2,
$
the flux is non-zero and the dilaton is non-constant.
\end{theorem}

\begin{proof}
At the diagonal data the two instantons coincide. Thus $H_i=0$, $\Phi=\Phi_0$, and we get that the $G_2$-structure must be torsion-free, see Remark \ref{rmk:torsionfree}.
Every ALC member of $\mathbb B_7$ has the metric limits of Theorem~\ref{thm:U1-heterotic-openness}.
The interior condition gives
$g_\infty=\widehat g_\infty>1$. 
Theorem~\ref{thm:U1-heterotic-openness} therefore applies to every sufficiently small perturbation of the six initial parameters in the statement.

By \eqref{eq:U1-heterotic-Phi-expansion}, 
$(g_1)^2+2(f_1)^2  \ne(\widehat g_1)^2+2(\widehat f_1)^2$
gives $\ddot\Phi(0)\ne0$,
so \(\Phi\) is non-constant. The dilaton equation then gives \(H\not\equiv0\), since \(H\equiv0\) would imply \(\dot\Phi\equiv0\).
\end{proof}

\renewcommand{\refname}{Bibliography}
\bibliographystyle{alpha}
\bibliography{mbiblio}

\begin{thebibliography}{CGFMT26}

\bibitem[AB15]{AB15}
M.M. Alexandrino and R.G. Bettiol.
\newblock {\em Lie Groups and Geometric Aspects of Isometric Actions}.
\newblock Springer, 2015.

\bibitem[Alo24]{Alo23}
I.~Alonso.
\newblock {New examples of $G_2$-instantons on $\R^4 \times S^3$}.
\newblock {\em J. Geom. Phys.}, 206:105292, 2024.

\bibitem[Alo25]{Alo22}
I.~Alonso.
\newblock {Coclosed $G_2$-structures on $\text{SU}(2)^2$-invariant cohomogeneity one manifolds}.
\newblock {\em Ann. Glob. Anal. Geom.}, 65(1), 2025.

\bibitem[AMW25]{AMW25}
I.~Alonso, J.~Madnick, and E.A. Windes.
\newblock {Gauge theory on $T^*CP^2$: explicit Sp(2)-instantons, HYM connections, and Spin(7)-instantons}, 2025.
\newblock arXiv:2508.17119.

\bibitem[AS22]{AS22}
I.~Alonso and F.~Salvatore.
\newblock {On the existence of balanced metrics on six-manifolds of cohomogeneity one}.
\newblock {\em Ann. Glob. Anal. Geom.}, 61:309–331, 2022.

\bibitem[BGGG01]{Brandhuber01}
A.~Brandhuber, J.~Gomis, S.~Gubser, and S.~Gukov.
\newblock {Gauge theory at large N and new $G_2$ holonomy metrics}.
\newblock {\em J. Geom. Phys.}, 44:179--204, 2001.

\bibitem[Bog13]{Bogoyavlenskaya13}
O.~A. Bogoyavlenskaya.
\newblock {On a new family of complete $G_2$-holonomy Riemannian metrics on $S^3 \times \mathbb{R}^4$}.
\newblock {\em Sib. Math. J.}, 54(3):431–440, 2013.
\newblock Translation of Sibirsk. Mat. Zh. 54(3):551–562, 2013.

\bibitem[Bry06]{Bryant05}
R.~L. Bryant.
\newblock {Some remarks on $G_2$-structures}.
\newblock In {\em Proceedings of Gökova Geometry-Topology Conference 2005}, pages 75-109. Gökova Geometry/Topology Conference (GGT), Gökova, 2006.

\bibitem[BS89]{BS89}
R.~L. Bryant and S.~M. Salamon.
\newblock {On the construction of some complete metrics with exceptional holonomy}.
\newblock {\em Duke Math. J.}, 58(3):829–850, 1989.

\bibitem[CGFMT26]{CGMT26}
A.~Clarke, M.~Garcia-Fernandez, A.~J. Moreno, and C.~Tipler.
\newblock {Large volume solutions of the heterotic system in dimension seven}, 2026.
\newblock arxiv:2612.12204.

\bibitem[CGFT20]{CGFT20}
A.~Clarke, M.~Garc\'ia-Fern\'andez, and C.~Tipler.
\newblock {$T$-Dual solutions and infinitesimal moduli of the $G_2$-Strominger system}, 2020.
\newblock arXiv:2005.09977.

\bibitem[Cla14]{Clarke14}
A.~Clarke.
\newblock {Instantons on the exceptional holonomy manifolds of Bryant and Salamon}.
\newblock {\em J. Geom. Phys.}, 82:84–97, 2014.

\bibitem[CV97]{CV97}
A.~H. Chamseddine and M.~S. Volkov.
\newblock Non-abelian bogomol'nyi-prasad-sommerfield monopoles in $\mathit{N}\phantom{\rule{0ex}{0ex}}=\phantom{\rule{0ex}{0ex}}4$ gauged supergravity.
\newblock {\em Phys. Rev. Lett.}, 79:3343--3346, 1997.

\bibitem[dBFM26]{dBFM26}
V.~del Barco, U.~Fowdar, and A.~Moreno.
\newblock Isometric solutions to the heterotic {$G_2$}-system, 2026.
\newblock arXiv:2605.05970.

\bibitem[dlOLS18]{Ossa17}
X.~de~la Ossa, M.~Larfors, and E.~E. Svanes.
\newblock {The infinitesimal moduli space of heterotic $G_2$ systems}.
\newblock {\em Commun. Math. Phys.}, 360:727–775, 2018.

\bibitem[FGF26]{FGF26}
L.~Foscolo and M.~García-Fernández.
\newblock {Cohomogeneity one solutions of the IIB system}, 2026.
\newblock arxiv:2609.28280.

\bibitem[FH17]{FH17}
L.~Foscolo and M.~Haskins.
\newblock {New $G_2$-holonomy cones and exotic nearly K\"ahler structures on $S^6$ and $S^3 \times S^3$}.
\newblock {\em Ann. of Math. (2)}, 185(1):59–130, 2017.

\bibitem[FHN21]{FHN21}
L.~Foscolo, M.~Haskins, and J.~Nordström.
\newblock {Infinitely many new families of complete cohomogeneity one $G_2$-manifolds: $G_2$ analogues of the Taub--NUT and Eguchi--Hanson spaces}.
\newblock {\em J. Eur. Math. Soc.}, 23(7):2153–2220, 2021.

\bibitem[FI02]{FI02}
T.~Friedrich and S.~Ivanov.
\newblock {Parallel spinors and connections with skewsymmetric torsion in string theory}.
\newblock {\em Asian J. Math.}, 6:303–336, 2002.

\bibitem[FI03]{FI03}
T.~Friedrich and S.~Ivanov.
\newblock {Killing spinor equations in dimension 7 and geometry of integrable $G_2$-manifolds}.
\newblock {\em J. Geom. Phys.}, 48:1–11, 2003.

\bibitem[FIUV11]{FIUVdim78}
M.~Fern\'andez, S.~Ivanov, L.~Ugarte, and R.~Villacampa.
\newblock {Compact supersymmetric solutions of the heterotic equations of motion in dimensions 7 and 8}.
\newblock {\em Adv. Theor. Math. Phys.}, 15:245--284, 2011.

\bibitem[FIUV15]{FIUVas15}
M.~Fern\'andez, S.~Ivanov, L.~Ugarte, and D.~Vassilev.
\newblock {Quaternionic Heisenberg Group and Heterotic String Solutions with Non-Constant Dilaton in Dimensions 7 and 5}.
\newblock {\em Commun. Math. Phys.}, 339:199--219, 2015.

\bibitem[FMMR24]{FMR24}
A.~Fino, L.~Martín-Merchán, and A.~Raffero.
\newblock The twisted $g_2$ equation for strong $g_2$-structures with torsion.
\newblock {\em Pure Appl. Math. Q.}, 20(6):2711--2767, 2024.

\bibitem[GLL12]{GLL12}
J.~Gray, M.~Larfors, and D.~Lüst.
\newblock {Heterotic domain wall solutions and SU(3) structure manifolds}.
\newblock {\em JHEP}, 1208:099, 2012.

\bibitem[GMPW04]{Gauntlett04a}
J.~Gauntlett, D.~Martelli, S.~Pakis, and D.~Waldram.
\newblock {G-Structures and Wrapped NS5-Branes}.
\newblock {\em Commun. Math. Phys.}, 247:421–445, 2004.

\bibitem[GMW04]{Gauntlett04b}
J.~Gauntlett, D.~Martelli, and D.~Waldram.
\newblock {Superstrings with intrinsic torsion}.
\newblock {\em Phys. Rev. D}, 69:421–445, 2004.

\bibitem[GMWK01]{Gauntlett01}
J.~Gauntlett, D.~Martelli, D.~Waldram, and N.~Kim.
\newblock Fivebranes wrapped on {SLAG} three-cycles and related geometry.
\newblock {\em JHEP}, 2001(11):018, 2001.

\bibitem[GN95]{GN95}
M.~Günaydin and H.~Nicolai.
\newblock {Seven-dimensional octonionic Yang--Mills instanton and its extension to an heterotic string soliton}.
\newblock {\em Phys. Lett. B}, 259:169--172, 1995.

\bibitem[GS25]{GS24}
M.~Galdeano and L.~Stecker.
\newblock {The heterotic G2 system with reducible characteristic holonomy}.
\newblock {\em J. Geom. Phys}, 217:105635, 2025.

\bibitem[HN12]{HN11}
D.~Harland and C.~N{\"o}lle.
\newblock {Instantons and Killing spinors}.
\newblock {\em J. High Energy Phys.}, 2012(82), 2012.

\bibitem[Hul86]{Hull}
C.~Hull.
\newblock {Superstring compactifications with torsion and space-time supersymmetry}.
\newblock In {\em Turin 1985 Proceedings Superunification and Extra Dimensions}, pages 347--375., Gökova, 1986.

\bibitem[HY15]{HY14}
K.~Hinoue and Y.~Yasui.
\newblock {Heterotic Solutions with $G_2$ and Spin$(7)$ Structures}.
\newblock {\em JP J. Geom. Topol.}, 17:17--48, 2015.

\bibitem[II05]{Ivanov05}
P.~Ivanov and S.~Ivanov.
\newblock {$SU(3)$-instantons and $G_2$,$Spin(7)$-Heterotic String Solitons}.
\newblock {\em Commun. Math. Phys.}, 259:79--102, 2005.

\bibitem[LE23]{Lotay21}
J.~Lotay and H.~Sá Earp.
\newblock The heterotic {$G_2$} system on contact {Calabi--Yau} 7-manifolds.
\newblock {\em Trans. Amer. Math. Soc. Ser. B}, 10:907--943, 2023.

\bibitem[LM11]{Lukas11}
A.~Lukas and C.~Matti.
\newblock {G-structures and Domain Walls in Heterotic Theories}.
\newblock {\em JHEP}, 1101:151, 2011.

\bibitem[LO18]{Lotay17}
J.~Lotay and G.~Oliveira.
\newblock {$SU(2)^2$-invariant $G_2$-instantons}.
\newblock {\em Math. Ann.}, 371:961--1011, 2018.

\bibitem[Mal74]{Mal74}
B.~Malgrange.
\newblock {Sur les points singuliers des équations différentielles}.
\newblock {\em Enseignement Math.}, 20(2):147–176, 1974.

\bibitem[Mic08]{Mic08}
P.~W. Michor.
\newblock {\em Topics in Differential Geometry}, volume~93 of {\em Graduate Studies in Mathematics}.
\newblock American Mathematical Society, Providence, RI, 2008.

\bibitem[MN01]{MN01}
J.~Maldacena and C.~Nunez.
\newblock {Towards the large N limit of pure N=1 superYang-Mills}.
\newblock {\em Phys. Rev. Lett.}, 86:588--591, 2001.

\bibitem[MS13]{MS13}
T.~B. Madsen and S.~Salamon.
\newblock {Half-flat structures on $S^3 \times S^3$}.
\newblock {\em Ann. Glob. Anal. Geom.}, 44(4):369–390, 2013.

\bibitem[SH10]{Schulte10}
F.~Schulte-Hengesbach.
\newblock {Half-flat structures on Lie groups}, 2010.
\newblock Ph.D. thesis.

\bibitem[ST25]{ST24}
J.~Stein and M.~Turner.
\newblock {$G_2$-instantons on the ALC members of the $\mathbb{B}_7$ family}.
\newblock {\em Ann. Global Anal. Geom.}, 67(22), 2025.

\bibitem[Str86]{[30]Strominger}
A.~Strominger.
\newblock {Superstrings with torsion}.
\newblock {\em Nucl. Phys. B}, 274 (2):253–284, 1986.

\end{thebibliography}

\end{document}